                    \def\version{\today}                       %

 \documentclass[reqno,11pt]{amsart}
 \usepackage{amsmath, amsthm, a4, latexsym, amssymb, mathtools, enumitem, xcolor, color, tikz-cd,todonotes}
\usepackage[unicode]{hyperref}
\usepackage{srcltx}

\def\@rmrk#1#2{\refstepcounter
    {#1}\@ifnextchar[{\@yrmrk{#1}{#2}}{\@xrmrk{#1}{#2}}}

\makeatletter\@addtoreset{equation}{section}\makeatother

 \newfont{\bfit}{cmbxti10 scaled 1200}

\renewcommand{\subsection}{\secdef \subsct\sbsect}
\newcommand{\subsct}[2][default]{\refstepcounter{subsection}
\vspace{0.15cm}
{\flushleft\bf \arabic{section}.\arabic{subsection}~\bf #1  }
\nopagebreak\nopagebreak}
\newcommand{\sbsect}[1]{\vspace{0.1cm}\noindent
{\bf #1}\vspace{0.1cm}}

{\nopagebreak {\hfill\rule{2mm}{2mm}}\\ }

\newtheorem{theorem}{Theorem}[section]
\newtheorem{lemma}[theorem]{Lemma}
\newtheorem{cor}[theorem]{Corollary}
\newtheorem{prop}[theorem]{Proposition}

\newtheorem{claim}[theorem]{Claim}
\newtheorem{theorem*}{Theorem}
\newtheorem{question}[theorem]{Question}

\newtheoremstyle{thm}{1.5ex}{1.5ex}{\itshape\rmfamily}{}
{\bfseries\rmfamily}{}{2ex}{}

\newtheoremstyle{rem}{1.3ex}{1.3ex}{\rmfamily}{}
{\itshape\rmfamily}{}{1.5ex}{}
\theoremstyle{rem}

\refstepcounter{subsubsection}

\newcommand{\z}{\mathbb{Z}}

\def\thebibliography#1{\section*{References}
  \list%
  {\arabic{enumi}.}%
    {\settowidth\labelwidth{[#1]}\leftmargin\labelwidth
    \advance\leftmargin\labelsep
    \parsep0pt\itemsep0pt
    \usecounter{enumi}}
    \def\newblock{\hskip .11em plus .33em minus .07em}
    \sloppy                   
    \sfcode`\.=1000\relax}

\begin{document}
\title[On random spanning line and spanning tree approximations]
{\large On random spanning line and spanning tree approximations}
\author[Cosmas Kravaris, Konstantin Recke]{}
\maketitle
\thispagestyle{empty}
\vspace{-0.5cm}

\centerline{{\sc Cosmas Kravaris}\footnote{Department of Mathematics, Princeton University, USA \href{mailto:ck6221@princeton.edu}{c\texttt{k6221@princeton.edu}}} and {\sc Konstantin Recke}\footnote{Mathematical Institute, University of Oxford, UK  \href{mailto:konstantin.recke@maths.ox.ac.uk}{\texttt{konstantin.recke@maths.ox.ac.uk}}}}

\bigskip
\begin{center}
    \texttt{PRELIMINARY VERSION}
\end{center}
\bigskip

\begin{center}
\version
\end{center}

\begin{quote}
{\bf Abstract.} 
We study optimal expected distortion of distances in random spanning lines of finitely generated, infinite, amenable groups. We give upper and lower bounds in terms of the isoperimetric profile. Our main result is a lower bound which is based on a homotopy argument for spanning lines, building on a classical idea of Harper~\cite{H64}. 
The upper bound is based on a multiscale argument in the spirit of Benjamini, Lyons, Peres and Schramm~\cite{BLPS99}
and Delabie, Koivisto, Le Ma{î}tre and Tessera~\cite{DKLT22}. 
The bounds are sharp for several examples; we determine for which regular sublinear functions $\varphi: [1,\infty) \to [1,\infty)$ the groups $\z$ and $G$ are $(\varphi,L_0)$-orbit equivalent when $G = \z^d$, $d\ge2$, or the lamplighter group $G = \mathbb Z_2 \wr \z$.
Finally, we introduce a parameter associated to a finitely generated infinite group, which we call the tree exponent, and compute it for the lamplighter groups $\mathbb Z_2 \wr \mathbb Z^d$ for every $d \in \mathbb N$.
\end{quote}

\section{Introduction}

Spanning lines and trees on graphs and metric spaces have been studied in several contexts including probability theory, geometric and measurable group theory, and theoretical computer science; we refer to Section~\ref{sec:Discussion} for background. In this paper, we make further progress on the following quantitative question.

\begin{question} \label{question:main}
How well can we approximate a Cayley graph by an invariant random spanning line or tree?
\end{question}

We start with the $d$-dimensional lattice $\mathbb Z^d$, $d\ge2$. It is well-known that $\mathbb Z^d$ admits an invariant random spanning line, i.e.~a random spanning subgraph $L$ isomorphic to a bi-infinite path whose distribution is invariant under shifts. It follows from a standard growth argument that any deterministic spanning line $L$ on $\mathbb Z^d$ satisfies
$$
\sup_{u,v\in\mathbb Z^d} \, \frac{d_{L}(u,v)}{d_{\mathbb Z^d}(u,v)} = \infty.
$$
The same statement is true for spanning trees. A natural relaxation, for random $L$, is to consider an average notion of distortion for fixed pairs of points. More precisely, we may consider the expected distortion $\mathbb E[d_L(u,v)]$, where $u,v\in \mathbb Z^d$, $L$ is an invariant random spanning line or tree and $d_L(\cdot,\cdot)$ is the intrinsic distance in~$L$. It is not difficult to see that this quantity must still be infinite, see e.g.~\cite{MD86} for an exact minimizer of $\mathbb E[d_L(u,v)]$ on the grid $[N]^2$ of side-length $N \in \mathbb{N}$. We will instead make sense of an optimal {\em modulus of integrability} which (roughly) corresponds to the fastest possible tail decay of the random variable $d_L(u,v)$ where $u\sim v$ is a graph edge.\footnote{For instance, the estimate \eqref{equ:ExistenceZd} gives the tail bound: $\mathbb{P}(d_L(u,v) > t) \lesssim t^{-d}(\log t)^{d\beta}$ for every $t>2$.}
(This notion is closely related to quantitative measure equivalence between $\mathbb Z^d$ and $\mathbb Z$, see Section~\ref{sec:ApplOE}. It is also closely related to Harper's edge-sum problem on the grid, see Section~\ref{sec:Discussion}.) Concretely, it can be proved by standard arguments (see Appendix~\ref{appendix:linesZd}) that there exists an invariant random spanning line $L\subset\mathbb Z^d$ such that for every $\beta>1$,
\begin{equation} \label{equ:ExistenceZd}
\max_{e=[u,v]\in E(\mathbb Z^d)} \mathbb E \bigg[ \frac{d_L(u,v)^{1/d}}{1+\log^\beta(d_L(u,v))} \bigg] < \infty;
\end{equation}
see also~~\cite[Theorem 6.12]{DKLT22} where this is shown for spanning lines which are not required to be subgraphs 
We prove the following matching lower bound.
While finalizing this version, we learned that Theorem~\ref{thm:OptimalLinesZd} below was proved independently in the recent work of Jiao~\cite{J26} (see the discussion after Question~\ref{q:DKLT} for more details). 

\begin{theorem}[Optimal spanning lines in $\mathbb Z^d$] \label{thm:OptimalLinesZd}
Let $d\ge2$. Every invariant random spanning line $L\subset\mathbb Z^d$ satisfies
$$
\max_{e=[u,v]\in E(\mathbb Z^d)} \mathbb E \bigg[ \frac{d_L(u,v)^{1/d}}{1+\log(d_L(u,v))} \bigg] = \infty.
$$
\end{theorem}

Theorem~\ref{thm:OptimalLinesZd} improves the lower bound $\max_{e=[u,v]\in E(\mathbb Z^d)} \mathbb E [d_L(u,v)^{1/d}] = \infty$ due to Correia~\cite{C25}.

Theorem~\ref{thm:OptimalLinesZd} follows from our first main result (Theorem~\ref{thm:SharpLowerBound}) which applies in much greater generality. Indeed, we will prove sharp lower bounds for lines which are not required to be subgraphs of $\mathbb Z^d$, which are not required to be invariant in distribution, and which span an arbitrary amenable group in place of $\mathbb Z^d$. Notably, we use this general version to answer a special case of a question of Delabie, Koivisto, Le Ma{í}tre and Tessera \cite{DKLT22} about quantitative orbit equivalence between amenable groups and the integers $\mathbb Z$. Again, this question was resolved independently by Jiao~\cite{J26}. We refer to Section~\ref{sec:SharpLowerBound} below for more details about this question, for the statement of our general lower bound, its strategy of proof and further applications.

Returning to~\eqref{equ:ExistenceZd}, we also investigate the existence of invariant random spanning lines with controlled distortion in the general setting of Cayley graphs of amenable groups. We provide a construction of such spanning lines (Theorem~\ref{thm:GeneralConstruction}).

Regarding approximations by random spanning trees, in the case of $\mathbb Z^d$, standard arguments (see e.g.~\cite[Theorem~6.1]{AKPW95}) give an invariant random spanning tree $T\subset\mathbb Z^d$ such that for every $\beta>1$
\begin{equation} \label{equ:ExistenceZdTrees}
\max_{e=[u,v]\in E(\mathbb Z^d)} \mathbb E \bigg[ \frac{d_T(u,v)}{1+\log^\beta(d_T(u,v))} \bigg] < \infty.
\end{equation}
Alon, Karp, Peleg and West~\cite{AKPW95} proved a matching lower bound:

\begin{theorem}[Alon-Karp-Peleg-West~\cite{AKPW95}; Optimal spanning trees in $\mathbb Z^d$] \label{thm:OptimalTreesZd}
Let $d\ge2$. Every invariant random spanning tree $T\subset\mathbb Z^d$ satisfies
$$
\max_{e=[u,v]\in E(\mathbb Z^d)} \mathbb E \bigg[ \frac{d_T(u,v)}{1+\log(d_T(u,v))} \bigg] = \infty.
$$
\end{theorem}

In particular, Theorem~\ref{thm:OptimalTreesZd} shows that the ``optimal exponent" for random spanning trees in $\mathbb Z^d$ is equal to one in any dimension. In contrast, we show in Theorem~\ref{thm:LampTrees} below that it is $1/d$ for the standard $d$-dimensional lamplighter $\mathbb Z_2\wr \mathbb Z^d$.
 
Theorem~\ref{thm:OptimalLinesZd} and Theorem~\ref{thm:OptimalTreesZd} answer Question~\ref{question:main} for Euclidean lattices~$\mathbb Z^d$ which are the guiding examples for our work. Having highlighted these, we now provide a description of the general setting we consider and our main results.

\subsection{The setting.} 
\;\\ Let $\Gamma$ be a finitely generated, infinite group and fix a right Cayley graph $G=(V,E)$ of $\Gamma$ with respect to a finite and symmetric generating set\footnote{The results will depend on the choice of Cayley graph only through the constants.}. The main deterministic objects of interest are the following.
\begin{itemize}
\item[--] A {\bf spanning line of the group $\Gamma$} is a connected graph on vertex set $\Gamma$ isomorphic to a bi-infinite path. A {\bf spanning tree of the group  $\Gamma$} is a connected graph on vertex set $\Gamma$ without cycles. 
\item[--] A {\bf spanning line of the graph  $G$} is a connected subgraph of $G$ with vertex set $V$ isomorphic to a bi-infinite path. A {\bf spanning tree of the graph  $G$} is a connected subgraph of $G$ with vertex set $V$ and without cycles. 
\end{itemize}
Note the distinction: in the last two cases, we restrict to genuine subgraphs of the fixed reference graph $G$ while we allow for jumps in the first two cases. We will be interested in random versions. We define a {\bf random spanning line} of $\Gamma$ to be a random variable taking values in the space of spanning lines of~$\Gamma$. Some desirable properties such a random variable could have are listed below:
\begin{itemize}
\item[--] it is {\bf invariant} if its distribution is invariant under left translations by $\Gamma$.
\item[--] it is a {\bf factor of i.i.d.}~(FIID) if it is a $\Gamma$-equivariant measurable function of the process of i.i.d.~${\rm Unif}([0,1])$-labels on the vertices. 
\end{itemize}
Invariant, resp.~FIID, random spanning lines, resp.~trees, of $\Gamma$ and $G$ are defined analogously. 

For the purpose of systematically studying optimal random spanning lines and trees, we need to introduce an assumption on the underlying group. Recall that $\Gamma$ is {\bf amenable}, if its Cayley graph (equivalently, every Cayley graph) satisfies 
$$
\inf \bigg\{ \frac{|\partial A|}{|A|} : \emptyset \neq A \subset V, A \mbox{ finite} \bigg\}=0,
$$
where $\partial A$ denotes the set of vertices in $V\setminus A$ with a neighbor in $A$. It is well-known that $\Gamma$ admits an invariant random spanning line if and only if it is amenable. Therefore, we 
$$
\underline{\text{assume throughout that} \, \, \Gamma \, \, \text{is amenable}}.
$$

\subsection{Main theorem: sharp lower bound for the distortion of random spanning lines.}\label{sec:SharpLowerBound} 
\;\\ To state our first main result, we need to recall some notions related to isoperimetry. 

The {\bf isoperimetric profile} is defined for all $n\ge1$ as
\begin{equation} \label{def-IP}
j_{\Gamma}(n) = \sup \bigg\{ \frac{|A|}{|\partial A|} : 1\le |A| \le n \bigg\}.
\end{equation}
This function depends on the choice of Cayley graph but its asymptotic behavior does not. For our lower bound, we use the following variation (see Lemma~\ref{lm:B1} for its connection with the isoperimetric profile). Closely related notions appear in the literature for instance in~\cite{HMT20,HT24}. Given a finite $F\subset V$, define for $1\le n< |F|$:
$$
j_{\Gamma,F}(n) = \sup \bigg\{ \frac{|A\cap F|}{|\partial A \cap F|} : A\subset F, 1\le |A| \le n, |\partial A \cap F|\ne 0 \bigg\}.
$$
The following is the main theorem of this paper.
 
\begin{theorem}[Lower bound for spanning lines] \label{thm:SharpLowerBound} Let $\varphi: [1,\infty) \to (0,\infty)$ be an increasing, twice differentiable function such that $\varphi'(t)\sqrt{t}$ is non-increasing. Then for every finite connected $F \subset \Gamma$ and every spanning line $L$ of $F$, 
    $$
    \dfrac{1}{|F|}\sum_{u,v\in F, [u,v]\in E} \varphi(d_L(u,v)) \gtrsim_\varphi \sum_{k=1}^{\log_2|F|-1}\varphi(2^k) \left(\dfrac{1}{j_{\Gamma,F}(2^{k-1})} - \dfrac{1}{j_{\Gamma,F}(2^{k})}\right) + \dfrac{\varphi(|F|)}{j_{\Gamma,F}(|F|/2)}- \dfrac{\varphi(2)}{j_{\Gamma,F}(1)}.
    $$
\end{theorem}

We refer to Section~\ref{sec:ProofStrategy} for the ideas of the proof.
We remark that Theorem \ref{thm:SharpLowerBound} holds in much greater generality, when $F$ is replaced by an arbitrary finite graph and $j_{\Gamma,F}$ is replaced by the isoperimetric profile (i.e. the small set expansion of the finite graph).

\subsection{Applications of Theorem~\ref{thm:SharpLowerBound} to quantitative orbit equivalence.} \label{sec:ApplOE} 
\;\\ A celebrated result of Ornstein and Weiss~\cite{OW80} implies that all infinite countable amenable groups admit an orbit equivalence coupling, where an {\bf orbit equivalence coupling} between two finitely generated groups $\Gamma=\langle S_\Gamma \rangle$ and $\Lambda=\langle S_\Lambda \rangle$ is defined to be a probability space $(X,\mu)$ together with free measure-preserving actions of $\Gamma$ and $\Lambda$ which have the same orbits. In particular, orbit equivalence does not capture coarse geometric invariants. More refined notions, however, have been shown to capture meaningful geometric invariants, see e.g.~the work of Bader, Furman, and Sauer~\cite{BFS13} and Austin~\cite{A16}. Recently, Delabie, Koivisto, Le Ma{í}tre and Tessera~\cite{DKLT22} developed a framework for studying quantitative orbit equivalence. The general definition is as follows: given an orbit equivalence coupling as above, we may consider on $X$ the Schreier graph metrics $d_{S_\Gamma}$ and $d_{S_\Lambda}$ and, for each $\gamma\in\Gamma$ and $\lambda\in\Lambda$, the functions $x\mapsto d_{S_\Lambda}(x,\gamma x)$ and $x\mapsto d_{S_\Gamma}(x,\lambda x).$
Since the actions have the same orbits, these functions belong to the space $L^0(X,\mu,\mathbb R)$ of measurable maps $X\to\mathbb R$. For unbounded increasing positive functions $\varphi,\psi : (0,\infty) \to (0,\infty)$, the above is called a {\bf $(\varphi,\psi)$-integrable orbit equivalence coupling} from $\Gamma$ to $\Lambda$ if for every $\gamma\in\Gamma$ and $\lambda\in \Lambda$, there exist constants $c_\gamma,c_\lambda>0$ such that
$$
\int \varphi( d_{S_\Lambda}(x,\gamma x)/c_\gamma) \mu(dx), \int \psi( d_{S_\Gamma}(x,\lambda x)/c_\lambda) \mu(dx) < \infty.
$$
For the specific choice $\varphi_p(t)=t^{p}$, $p\in[0,\infty]$, we also write $L^p$ instead of $\varphi_p$. This is the notion of quantitative orbit equivalence which, together with the more flexible notion of {\em integrable measure equivalence}, was studied systematically for amenable groups in~\cite{DKLT22} to which we refer for background. 

A particularly interesting result proved in~\cite{DKLT22} is that for $n<m$, there exists an orbit equivalence coupling between $\mathbb Z^m$ and $\mathbb Z^n$ which is $(L^p,L^p)$-integrable for every $p<n/m$, while there does not exist a measure equivalence coupling which is $(L^p,L^p)$-integrable for $p>n/m$. They asked about the existence of a measure equivalence coupling at the critical exponent $p=n/m$, which was very recently answered negatively by Correia~\cite{C25}. They also asked the following more precise question because the corresponding threshold shows up as the natural boundary case of their construction.

\begin{question}[Delabie--Koivisto--Le Ma{í}tre--Tessera~{\cite[Question 6.14]{DKLT22}}] \label{q:DKLT}
 Let $n<m$, is there a $(\varphi, L^\infty)$-integrable measure equivalence coupling from $\mathbb Z^m$ to $\mathbb Z^n$, where $\varphi(x)=x^{n/m}/(1+\log(x))$? What about a $(\varphi,L^0)$-integrable measure equivalence coupling?
 \end{question}

This question was very recently resolved fully by Jiao~\cite{J26}. Theorem~\ref{thm:SharpLowerBound} allows us to address the special case of this question about quantitative orbit equivalence between $\mathbb Z^d$ and $\mathbb Z$. 

\begin{cor} \label{cor:LBPolynomial} Suppose that $\Gamma$ has polynomial growth of degree $d\ge2$. Let $\varphi: [1,\infty) \to (0,\infty)$ be an increasing, twice differentiable function such that $\varphi'(t)\sqrt{t}$ is non-increasing. Then there exist finite subsets $F_n \subset \Gamma$ with $F_n\uparrow \Gamma$ such that for every spanning line $L$ of $F_n$, 
$$
\dfrac{1}{|F_n|}\sum_{u,v\in F_n, [u,v]\in E} \varphi(d_L(u,v)) \gtrsim \sum_{k=1}^{\log_2 |F_n|/d-1} \dfrac{\varphi(2^{kd})}{2^{k}}.
$$
In particular, there does not exist a $(\varphi,L^0)$-integrable orbit equivalence coupling from $\mathbb Z^d$ to $\mathbb Z$ where $\varphi(x)=x^{1/d}/(1+\log(x))$.
\end{cor}

We emphasize that Theorem~\ref{thm:SharpLowerBound} can be readily applied to many further examples of interest, for instance to the lamplighter group $\mathbb Z_2\wr \mathbb Z$. 

\begin{cor} \label{cor:LBLamplighter}  There does not exist a $(\varphi,L^0)$-integrable orbit equivalence coupling from $\Gamma = \mathbb Z_2\wr \mathbb Z$ to $\mathbb Z$ where $\varphi(x)=\log(x)/(1+\log\log(x))$.
\end{cor}

It was shown in~\cite{DKLT22} that there exists an orbit equivalence coupling from the lamplighter $\mathbb Z_2\wr \mathbb Z$ to $\mathbb Z$ which is $(\varphi_\varepsilon,\exp)$-integrable, where $\varphi_\varepsilon(x)=\log(x)/(1+\log(\log(x))^{1+\varepsilon})$, for every $\varepsilon>0$, while there does not exist a measure equivalence coupling which is $(\log(x),L^0)$-integrable. In the special case of orbit equivalence, Corollary~\ref{cor:LBLamplighter} gives a sharp result. 

\subsection{Proof strategy for Theorem~\ref{thm:SharpLowerBound}.}\label{sec:ProofStrategy} 
\;\\Below we present a simplified account of the main ideas in the proof of our main result.

For simplicity, let us focus on a spanning line $L$ on the square grid $F=[n]^2$ where $n \in \mathbb N$.\footnote{In fact the authors first proved Theorem~\ref{thm:OptimalLinesZd} and then realized that the approach generalizes.}

\begin{figure}[h]
 \centering
 \includegraphics[width=6cm, height=6cm]{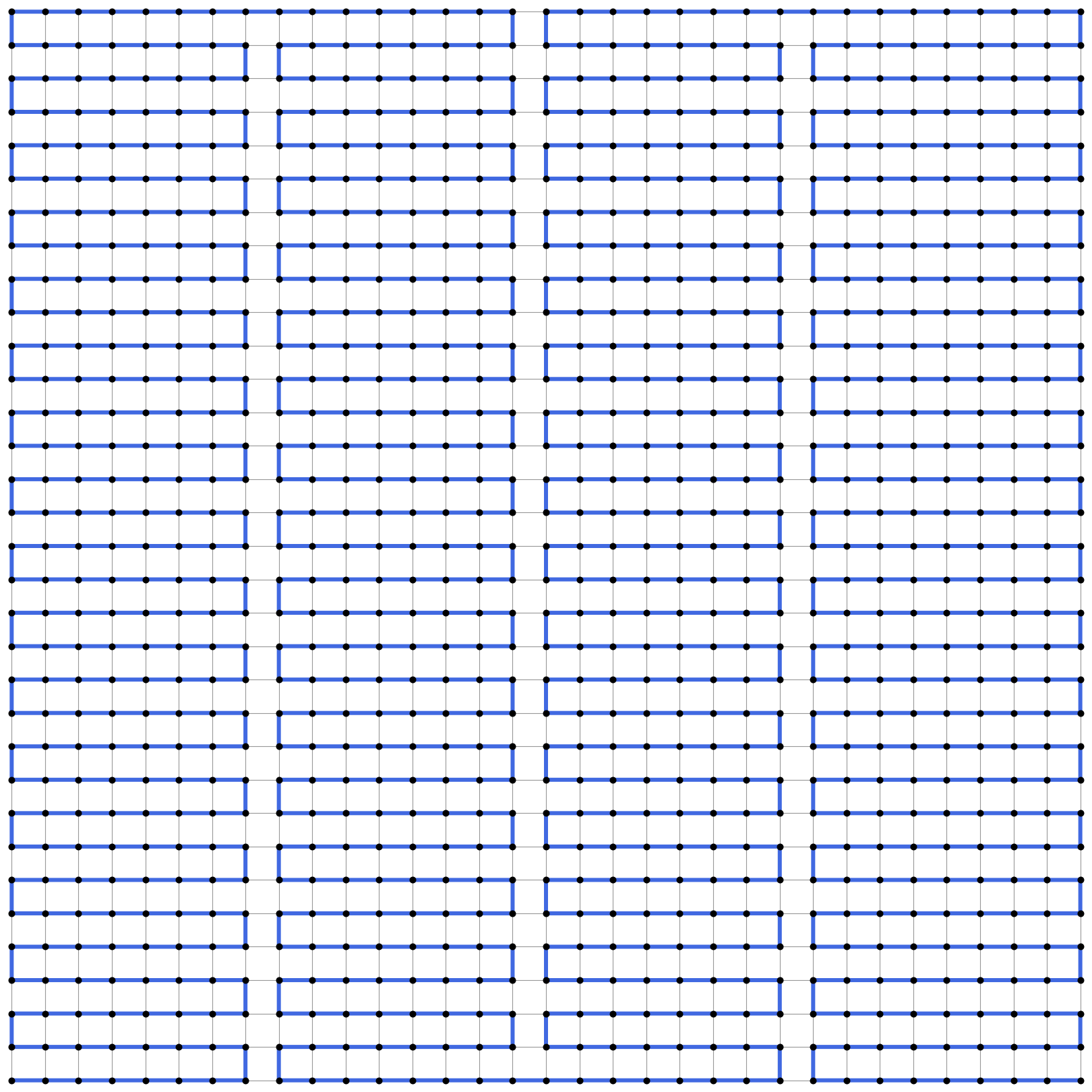}
 \caption{For this spanning line, the distances of grid edges $d_L(u,v)$ only attain three different scales. For the largest scale, the weak-type estimate fails.}
 \label{figure:only3scales}
\end{figure}

We first describe the multiscale approach of Alon, Karp, Peleg and West~\cite{AKPW95} for spanning trees and argue that it fails for spanning lines.
They show that for any $k = 0,1,2,...,\log_2(n)$ the number of edges $e=(u,v)$ on the grid such that $d_T(u,v) \geq 2^k$ is at least $n^2/2^k$.
This is an example of a \textit{weak type estimate}; using this estimate, one can split the expectation according to the edges $e=(u,v)$ with $d_T(u,v) \sim 2^k$ and obtain Theorem~\ref{thm:OptimalTreesZd}.
Theorem~\ref{thm:OptimalLinesZd} would follow if we could show that 
for any $k = 0,1,2,...,\log_2(n)$ the number of edges $e=(u,v)$ on the grid such that $d_L(u,v) \geq 2^{2k}$ is at least $n^2/2^k$.
Unfortunately, this weak type estimate does not hold as there exist spanning lines $L$ such that the distances of grid edges $d_L(u,v)$ only attain three different scales (see Figure \ref{figure:only3scales}).

Instead of the approach described above, our approach is to construct a \textit{homotopy of spanning line approximations} updating one point at a time. This idea is present in classical work of Harper \cite[p.~132, Equ.~1]{H64} who bounds the quantity $\mathbb{E}d_L(u,v)$ where $L$ is a random spanning line of the Hamming cube.\footnote{Our inspirations for this approach were Spencer's partial coloring method in discrepancy theory \cite{AS08}, and the Gaussian interpolation proof of Slepian's lemma \cite{vH16}.} 
We consider a sequence of weighted spanning lines $L_0,L_1,....,L_{n^2}$ where $L_i$ puts weight 1 on the first $i$ vertices and weight $0$ on the remaining $n^2-i$ many; this induces a weighted line metric $d_{L_i}$ on $F$.
We track how the left hand side in Theorem~\ref{thm:SharpLowerBound} changes along the sequence and lower bound the differences.
(In a sense, $L_0,L_1,....,L_{|F|}$ is a homotopy of lines which we differentiate.)
Denote by $v_i$ the vertex that we reveal at step $i$.
The only distances $d_{L_i}(v_{j},v_{j'})$ of edges $e= (v_j,v_{j'})$ that change at step $i \mapsto i+1$ are the ones where $j \leq i < j'$, and the change will be of the order\footnote{In Harper's analysis on the Hamming cube, $\varphi(x)=x$ and the change is always constant. In our setting, the difference becomes smaller as the distance grows (because $\varphi$ is sublinear), and we need to delicately analyze all distance scales to obtain a strong lower bound.}
\[\varphi(d_{L_{i+1}}(v_j,v_{j'})) - \varphi(d_{L_i}(v_j,v_{j'})) \asymp \varphi'(|i-j|).\]
As a result, we lower bound the increase of the left hand side at step $i \mapsto i+1$ by counting, for every scale $k = 0,1,2,..., 2 \log_2 n$, the number of edges $(v_j, v_{j'})$ where $i-2^k \leq j \leq i < j'$.

We apply the same count for the spanning line approximations that go \textit{backwards in time}.
Combining the two lower bounds, forwards and backwards in time, we lower bound the left hand side by counting, for every scale $k = 0,1,2,..., 2 \log_2 n$ and every $i \in \{2^k, 2^k +1, ...,n^2\}$, the size of the vertex boundary $\partial \{v_{i-2^k},...,v_{i-1}, v_{i}\}$.
At the very end of the proof, we apply the isoperimetric inequality.

We also point out that due to the above time reversal trick, our lower bound does not seem to carry over to other spanning structures on Cayley graphs (e.g. spanning trees, or spanning grids).

\subsection{Construction of invariant random spanning lines.} \label{sec:GeneralConstruction} 
\;\\ We now state our main result about {\em constructing} random spanning lines in general amenable groups with controlled distortion.

Recall that the {\bf F{\o}lner function} is defined for all $k\ge1$ as
\begin{equation} \label{def-FolnerFunction}
\text{F{\o}l}_\Gamma(k) = \inf \bigg\{ |A| \colon A\ne \emptyset, \frac{|\partial A|}{|A|} \le 1/k\bigg\}.
\end{equation}
It is the generalized inverse of the isoperimetric profile defined in~\eqref{def-IP}. We relate it to the distortion of random spanning lines through the following result.

\begin{theorem}[Construction of spanning lines]  \label{thm:GeneralConstruction}
There exists a FIID random spanning line $L$ of $\Gamma$ with the following property. For every unbounded increasing function $\varphi : \mathbb N\to[0,\infty)$,
$$
\max_{e=[u,v]\in E} \mathbb E [\varphi(d_L(u,v))] \lesssim_\varphi \sum_{k=1}^\infty \bigg( e^{-k} \varphi(\text{F{\o}l}_\Gamma(e^k)) + \sum_{t=k}^\infty  \varphi(\text{F{\o}l}_\Gamma(e^t)) e^{-t} \bigg).
$$
\end{theorem}

Note that Theorem~\ref{thm:GeneralConstruction} applies to every amenable group. It thus generalizes results about quantitative orbit equivalence with $\mathbb Z$ proved in \cite[Theorem 6.12]{DKLT22} under the additional assumption that there exist certain tilings by F{\o}lner sets. Our proof is different and instead based on a construction from group-invariant percolation theory~\cite{BLPS99} (carried out in Section~\ref{sec:Construction}). There is a price to pay for the level of generality: for $\mathbb Z^d$, we recover \eqref{equ:ExistenceZd} only for $\beta>2$. However, under additional assumptions (satisfied for $\mathbb Z^d$ and, more generally, assuming the condition on F{\o}lner tilings introduced in \cite{DKLT22}) the bounds can be improved to recover the precise result. We may also point out that in the case of $\mathbb Z^d$, Theorem~\ref{thm:GeneralConstruction} more than suffices to identify the optimal exponent. Since the upper bound depends only on the F{\o}lner function, this generalizes as follows.

\begin{cor} \label{cor:PolyGrowthUB} Suppose that $\Gamma$ has polynomial growth of degree $d\ge1$. Then there exists a FIID random spanning line $L$ of $\Gamma$ such that for every $\beta>2$
\begin{equation} \label{equ:PolyGrowthUB}
\max_{e=[u,v]\in E} \mathbb E \bigg[ \frac{d_L(u,v)^{1/d}}{1+\log^\beta(d_L(u,v))} \bigg] < \infty.
\end{equation}
\end{cor}
In particular, together with Corollary~\ref{cor:LBPolynomial}, there exists a random spanning line $L$ of $\Gamma$ such that $\sup_{e=[u,v]\in E} \mathbb E [d_L(u,v)^\alpha] < \infty$ for some $\alpha\in(0,1)$ if and only if $\Gamma$ has polynomial growth. In this case, we have that $1/\alpha$ equals the degree of polynomial growth for the supremal such $\alpha>0$.

\subsection{Random spanning tree exponents.} \label{sec:TreesFurther} 
\;\\ As pointed above, the optimal integrability exponent for $\mathbb Z^d$ is equal to $1$. We define the {\bf tree exponent}\footnote{One can define similar notions by seeking a stochastic embedding into dominating tree metrics, and the same results stated below hold for this variation of the definition.} of $\Gamma$ to be the supremal $0<\alpha\le1$ for which there exists a random spanning tree $T$ of $\Gamma$ and a constant $C\ge0$ such that
$$
d_G(u,v) \le C 
$$
for every $u,v\in V$ with $u\sim_Tv$ and 
$$
\quad \mathbb E [d_T(u,v)^\alpha] \le C
$$
for every edge\footnote{The definition does not depend on the choice of Cayley graph. It is slightly more general than considering only spanning sub-trees of the Cayley graph.} $e=[u,v]\in E$. Denote this value by ${\rm TreeExp}(\Gamma)$.

We now show that the lamplighters $\mathbb Z_2\wr \mathbb Z^d$, $d\ge1$, provide a family of groups with different tree exponents.

\begin{theorem} \label{thm:LampTrees} For every $d\ge1$, we have that ${\rm TreeExp}(\mathbb Z_2\wr \mathbb Z^d)=1/d$.
\end{theorem}

The proof naturally splits into two parts. We explicitly construct random spanning trees by taking a random translation of a fixed spanning tree suitably constructed on a hierarchical F{\o}lner decomposition (the use of such tilings is inspired by~\cite{DKLT22}).
The spanning tree construction for each F{\o}lner set is of independent interest.
We show that these random trees achieve the optimal exponent by proving an obstruction which relies on the fact that these graphs contain bi-Lipschitz copies of scaled Hamming cubes for suitable scaling choices (see Section~\ref{sec:TreeExp} for details). 

Finally, we record an obstruction based on compression exponents; see \cite{NP08,NP11} for background. The {\bf equivariant $L^1$-compression exponent} $\alpha_1^{\scriptscriptstyle{\#}}(\Gamma)$ of $\Gamma$ is defined to be the supremum over all those $\alpha\in[0,1]$ such that there exists an isometric action of $\Gamma$ on an $L^1$-space $E$ together with a $\Gamma$-equivariant map $f\colon\Gamma\to E$ such that $\Vert f(g)-f(h) \Vert_E \geq |g^{-1}h|^\alpha$ for all $g,h\in\Gamma$. The {\bf $L^1$-compression exponent} $\alpha_1^*(\Gamma)$ of $\Gamma$ is defined similarly without requiring the map to be equivariant (but required to be Lipschitz). It is well-known that amenable groups satisfy $\alpha_1^*(\Gamma)=\alpha_1^{\scriptscriptstyle{\#}}(\Gamma)$.

\begin{lemma}[$L^1$-compression obstruction] \label{lm:L1Obstruction} For every countable, finitely generated group $\Gamma$, we have that ${\rm TreeExp}(\Gamma)\le\alpha_1^{*}(\Gamma)$. 
\end{lemma}

Since there exist amenable groups with $L^1$-compression exponent equal to zero as shown by Austin~\cite{A11}, it follows from Lemma~\ref{lm:L1Obstruction} that there exists an amenable group $\Gamma$ with ${\rm TreeExp}(\Gamma)=0$.

Returning to Theorem~\ref{thm:LampTrees}, note that it implies that the $L^1$-compression obstruction recorded in Lemma~\ref{lm:L1Obstruction} is not sharp. Indeed, Theorem~\ref{thm:LampTrees} identifies ${\rm TreeExp}(\mathbb Z_2 \wr \mathbb Z^3)=1/3$, while it is known~\cite{NP11} that $\mathbb Z_2 \wr \mathbb Z^d$, for any $d\ge1$ has $L^1$-compression exponent equal to~$1$. The reason for this discrepancy is that Hamming cubes are $L^1$-metric spaces but they are not approximable by random spanning trees, see~\cite[Theorem~6.7]{AKPW95}. 

\subsection{Related work.} \label{sec:Discussion} 
\;\\ Random spanning lines and trees show up in various areas. We do not attempt to provide a comprehensive overview here but instead provide pointers to the literature where related problems have been studied. 

In the case of spanning lines of groups, there is the aforementioned classical result of Ornstein and Weiss that precisely amenable groups admit an invariant random spanning line. Our quantitative question is then the same as asking about the existence of a quantitative orbit equivalence with~$\mathbb Z$ (as developed in~~\cite{DKLT22} and reviewed in~Section~\ref{sec:ApplOE}~above). See~\cite{C25} for a more recent overview of results concerning quantitative orbit equivalence.

By the previous paragraph, only amenable groups can admit an invariant random spanning line inside their Cayley graph. In this setting, existence is a more subtle question. It was studied by Georgakopoulos and Lehner~\cite{GL21} who showed that Cayley graphs of Abelian groups admit an invariant random spanning line\footnote{Note that they use the term "double ray" instead of "line".}, see~\cite[Theorem~2]{GL21}, and that for every amenable Cayley graph $G$, the power $G^3$ admits an invariant random spanning line, see~\cite[Theorem~3]{GL21}. They leave as an open problem whether every amenable, one-ended Cayley graph admits an invariant random spanning line~\cite[Problem 5]{GL21} which was also asked in~\cite[Question~4.5]{BPT17}. In fact, even the corresponding deterministic existence question is open; see~\cite{GL21} for details. Finally, we may also point out the existence of the {\em UST Peano curve} which is an invariant random spanning line of the square grid $\mathbb Z^2$ arising naturally in probability theory, see e.g.~\cite{LP16}.

Random spanning trees of countable groups arise in probability and measurable group theory, in particular in the study of non-amenable groups. Since we focus on the amenable setting in this paper, let us only mention the following. Pemantle and Peres~\cite{PP00} defined a group to be {\em treeable}, if it admits an invariant random spanning tree. Some classes of non-amenable groups have been shown not to be treeable; see~\cite{PP00}. Treeability and random spanning trees are also closely related to the notion of {\em cost} in measurable group theory; see e.g.~\cite[Section~30]{KM04}. 

In the non-amenable setting, there seems to be an interesting difference between approximations by invariant and non-invariant random spanning trees: motivated by applications in Lipschitz free space theory, Gartland~\cite{G25} studied {\em stochastic embeddings} of groups and metric spaces into $\mathbb R$-trees and it follows from that work that there exist non-treeable groups which can be approximated by random (not necessarily invariant) $\mathbb R$-tree metrics with finite expected distortion.

The setting of random spanning trees inside Cayley graphs has received substantial attention in probability theory. Benjamini, Lyons, Peres and Schramm~\cite[Theorem~5.3]{BLPS99} showed that amenable Cayley graphs are characterized by the existence of an invariant random spanning tree with one or two ends. The fact that an invariant random spanning tree (or, more generally, a~connected component of an invariant percolation) of an amenable group has at most $2$ ends goes back to~\cite{BK89}. Timár~\cite{T19} proved that one-ended amenable Cayley graphs admit an invariant random spanning tree with one end. Interesting examples of random spanning trees can also be constructed using models known as random spanning forests, see for instance~\cite{LP16}. A well-known example is the {\em free uniform spanning forest} which is the weak limit of uniform spanning trees on finite exhaustions. It was shown to exist by Pemantle~\cite{P91} who also showed that, for $\mathbb Z^d$, it is a tree if and only if $d\le 4$.

In theoretical computer science, random spanning trees and stochastic embeddings into dominating tree metrics (which is a more general variation) have been fruitful for the design of approximation algorithms, see e.g.~\cite{AKPW95,Bar96,Bar98,FRT04}.

Finally, in combinatorial optimization, \textit{Harper's edge-sum problem}~\cite{H64} with exponent $q \in (0,\infty)$ on a finite graph $(V,E)$ seeks the optimal ordering $f:V \to \{1,2,3,...,|V|\}$ of the vertices which minimizes $\Sigma_{u\sim v} |f(u)-f(v)|^q$.
Note that this ordering corresponds to a spanning line (with jumps).
In~\cite{H64}, Harper solved the edge-sum problem on the Hamming cube with exponent $q=1$.
In~\cite{MD86}, Mitchison and Durbin determine the optimizers when $q=1$ on the standard grid $[N]^2$, they give an example which achieves the conjecturally optimal order of growth of the cost at the critical exponent $q=1/2$, and leave open the problem of finding an optimizer whenever $0<q<1$.

\medskip

{\bf\noindent Statement on AI use}. 
\;\\All proofs in this paper are human generated. 
We used AI (namely ChatGPT Plus and Claude~Fable~5) for proofreading, to find references, and to generate figures. 



\section{Sharp lower bound for spanning lines via isoperimetry and {Applications}} \label{sec:LowerBound}

In this section we prove our main Theorem \ref{thm:SharpLowerBound} (stated again below for the convenience of the reader).
We obtain, as a special case, Theorem \ref{thm:OptimalLinesZd} about~$\z^d$ and also examine two more examples: groups of polynomial growth and the classical lamplighter $\z_2 \wr \z$.
For a discussion of the proof strategy for Theorem \ref{thm:SharpLowerBound}, see Section \ref{sec:ProofStrategy}.

\begin{theorem}[Lower bound for spanning lines]
Let $\varphi: [1,\infty) \to (0,\infty)$ be an increasing, twice differentiable function such that $\varphi'(t)\sqrt{t}$ is non-increasing. Then for every finite connected $F \subset \Gamma$ and every spanning line $L$ of $F$, 
    \begin{align*}
    \dfrac{1}{|F|}\sum_{u,v\in F, [u,v]\in E} \varphi(d_L(u,v)) & \gtrsim_\phi \sum_{k=1}^{\log_2 |F|-1} (\varphi(2^{k+1})-\varphi(2^k)) \dfrac{1}{j_{\Gamma,F}(2^k)} \\
    & = \sum_{k=1}^{\log_2|F|-1}\varphi(2^k) \left(\dfrac{1}{j_{\Gamma,F}(2^{k-1})} - \dfrac{1}{j_{\Gamma,F}(2^{k})}\right) + \dfrac{\varphi(|F|)}{j_{\Gamma,F}(|F|/2)}- \dfrac{\varphi(2)}{j_{\Gamma,F}(1)}.
    \end{align*}
\end{theorem}

\begin{proof}
    \textbf{Step 1: Setting up the homotopy argument.}
    
    We consider weighted labels for each edge in $F$ each with weights $w(u,v) \in \{0,1,\infty\}$ for all $u,v\in F$.
    Each weight function induces a shortest path semi-metric on the "weighted complete graph" of $F$:
    $$d_{w}: F \times F \to [0,\infty].$$
    We will consider a "partial spanning line" and study how the summand above changes for each single update.
    We will update the weights from time $t = 0,....,|F|$ from the "all-zero" weight function $w_0(e) = 0$ for every edge $e$ to the weight function $w(e) = 1$ when $e \in L$ and $w(e) = \infty$ when $e \notin L$.
    Set $\varphi(0):=0$. Along each update, we keep track of the quantity:
    $$\sum_{u \sim v} \varphi(d_w(u,v))$$
    which starts at $0$ and ends at the desired quantity, where $u\sim v$ means that $u$ and $v$ are neighbors in~$G$.
    We will lower bound the updates at every step.
    That is, we get a "homotopy" of updates
    $$w_0 \to w_1 \to w_2 \to w_3 \to ... \to w_{|F|},$$
    and for each $t \in \{1,\ldots,|F|\}$ we lower bound:
    $$\sum_{u \sim v} \left[\varphi(d_{w_t}(u,v)) - \varphi(d_{w_{t-1}}(u,v))\right] \geq [\text{step } t \text{ lower bound}].$$
    At the end we simply sum the lower bound for each step.
    
    \textbf{Step 2: Constructing the homotopy.}
    
    We are given a line $L$ for $F$.
    It induces a linear order on the vertices of $F$ which we will write as
    $$\{v_1,v_2,v_3,...,v_{|F|}\}.$$
    {No assumption on $L$ beyond being a line is necessary; in particular, $L$ may take arbitrarily large jumps.}
    
    Given the weight $w_{t-1}$, we want to construct $w_t$.
    We will only change the edges that are incident to $v_t$.
    We set $w_t(uv_t) = 1$ when $uv_t \in L$ and $w_t(uv_t) = \infty$ otherwise.

    Observe that for each edge in the grid $(v_{s_1},v_{s_2})$ with $s_1 < s_2$, we have:
    \begin{align*}
        &d_{w_t}(v_{s_1},v_{s_2}) = d_L(v_{s_1},v_{s_2})\;\;\;\mbox{if}\;s_1<s_2\leq t, \\
        &d_{w_t}(v_{s_1},v_{s_2}) = d_L(v_{s_1},v_{t})\;\;\;\mbox{if}\;s_1\leq t < s_2, \\
        &d_{w_t}(v_{s_1},v_{s_2}) = 0\;\;\;\mbox{if}\;t < s_1<s_2.
    \end{align*}
    Therefore, at time $t$ the only edges whose distances change are those in the edge boundary $\partial \{v_1,...,v_t\}$, and these distances only increase by a unit.
    We write $Exp(t) = \partial \{v_1,...,v_t\}$ for the set of these edges, which we will call the \textbf{exposed edges at time t}.

    \textbf{Step 3: Differentiating the homotopy.}

    By the mean value theorem,
    $\varphi(x) - \varphi(x-1) \gtrsim_\varphi \varphi'(x)$ for all $x \in [1,\infty)$.
    
    This implies that we can lower bound the differences in the summand: 
    \begin{align*}
        & \sum_{u \sim v} \left[\varphi(d_{w_t}(u,v)) - \varphi(d_{w_{t-1}}(u,v))\right] 
   \gtrsim \sum_{(u,v) \in Exp(t-1)} \varphi'(d_{w_t}(u,v)) \\
    & \qquad \qquad \gtrsim\sum_{k = 1}^{\log_2 |F|} 
    \varphi'(2^k) \;|\{(u,v) \in Exp(t-1): d_{w_t}(u,v) \sim 2^{k}\}| \\
    & \qquad \qquad \gtrsim \sum_{k = 1}^{\log_2 |F|} \varphi'(2^k)\;|\{(u,v) \in Exp(t-1): d_{w_t}(u,v) \le 2^{k}\}|.
    \end{align*}
    The last line is a little technical and needs additional justification.
    In the $LHS$ each edge $(u,v)$ appears only once. Say $d_{w_t}(u,v) \sim 2^{k}$.
    In the $RHS$ that same edge will appear multiple times -- summing up all these terms and using the assumption that $\varphi'(t)\sqrt{t}$ is non-increasing, we get at most
    \begin{equation}\label{equ:term_correspondance}
        \sum_{l=k}^\infty \varphi'(2^l) = \sum_{l=k}^\infty \left(\dfrac{1}{\sqrt{2^l}}\varphi'(2^l) \sqrt{2^l}\right) \leq \varphi'(2^k) \sqrt{2^k} \left(\sum_{l=k}^\infty \dfrac{1}{\sqrt{2^l}}\right) \lesssim \varphi'(2^k) \sqrt{2^k} \dfrac{1}{\sqrt{2^k}} = \varphi'(2^k).
    \end{equation}
    Now~\eqref{equ:term_correspondance} and the correspondence of the terms in the $LHS$ and the $RHS$ justify the last line. 

    \textbf{Step 4: Summing up over all time, forwards and backwards.}

    Recall that $(v_{s_1},v_{s_2}) \in Exp(t)$ precisely when $s_1\leq t < s_2$ and $v_{s_2}\sim v_{s_1}$.
    Moreover, $(v_{s_1},v_{s_2}) \in Exp(t)$ and $d_{w_t}(v_{s_1},v_{s_2}) \leq 2^{k}$ precisely when $t - 2^{k} \leq s_1\leq t < s_2$ and $v_{s_2}\sim v_{s_1}$. This gives us the estimate:
    $$\sum_{u \sim v} \left[\varphi(d_{w_t}(u,v)) - \varphi(d_{w_{t-1}}(u,v))\right] \gtrsim \sum_{k = 1}^{\log_2 |F|} \varphi'(2^k) |\{v_{s_1} \sim v_{s_2} : t - 2^{k} \leq s_1\leq t < s_2\}|.$$
    We want to interpret the set $\{v_{s_1} \sim v_{s_2} : t - 2^{k} \leq s_1\leq t < s_2\}$  as the boundary of $\{v_{t-2^{k}},...,v_t\}$ that is \textit{"forward in time"}.
    The set $\{v_{s_1} \sim v_{s_2} : s_2 < t - 2^{k} \leq s_1 \leq t\}$
    will be the boundary of the set $\{v_{t-2^{k}},...,v_t\}$ that is \textit{"backwards in time"}.
    Notice that their union equals the standard edge boundary of $\{v_{t-2^{k}},\ldots,v_t\}$.
    Let us see how this intuition plays in the argument.

    Summing over all times $t$, we obtain:
    $$\sum_{u \sim v} \varphi(d_L(u,v)) \gtrsim \sum_{t=1}^{|F|} \sum_{k=1}^{\log_2 |F|} \varphi'(2^k) |\{v_{s_1} \sim v_{s_2} : t - 2^{k} \leq s_1\leq t < s_2\}|.$$

    We apply the exact same argument to the spanning line with reversed time, and we obtain:
    \begin{align*}
        \sum_{u \sim v} \varphi(d_L(u,v)) & \gtrsim \sum_{t=1}^{|F|} \sum_{k= 1}^{\log_2 (|F| - t)} \varphi'(2^k) |\{v_{s_1} \sim v_{s_2} : s_2 < t \leq s_1\leq t + 2^{k}\}| \\
        & = \sum_{t=1}^{|F|} \sum_{k= 1}^{\log_2 t} \varphi'(2^k) |\{v_{s_1} \sim v_{s_2} : s_2 < t-2^{k} \leq s_1\leq t\}| \\
        & = \sum_{k= 1}^{\log_2 |F|} \sum_{t=2^k}^{|F|}  \varphi'(2^k) |\{v_{s_1} \sim v_{s_2} : s_2 < t-2^{k} \leq s_1\leq t\}|,
    \end{align*}
    where we changed the order of summation in $t$ and in $k$.

    Summing up both forward and backward in time, we obtain:
    $$2\sum_{u \sim v} \varphi(d_L(u,v)) \gtrsim \sum_{k=1}^{\log_2 |F|} \sum_{t= 1}^{|F| - 2^{k}} \varphi'(2^k) |\partial \{v_t,v_{t+1},...,v_{t+2^{k}}\}|. 
    $$

    \textbf{Step 5: Using the isoperimetric inequality.}
    
    Via the isoperimetric profile function we obtain:
    \begin{align*} 
    2\sum_{u \sim v} \varphi(d_L(u,v)) & \gtrsim \sum_{k=1}^{\log_2 |F|} \sum_{t= 1}^{|F| - 2^{k}} \varphi'(2^k) 2^k \dfrac{1}{j_{\Gamma,F}(2^k)} \\
    & \ge \sum_{k=1}^{\log_2 |F|-1} \varphi'(2^k) 2^k \dfrac{1}{j_{\Gamma,F}(2^k)}(|F| - 2^k) \\
    & \geq \dfrac{|F|}{2}\sum_{k=1}^{\log_2 |F|-1} \varphi'(2^k) 2^k \dfrac{1}{j_{\Gamma,F}(2^k)}.
    \end{align*}

    We perform some basic manipulations to get the lower bound at a cleaner form.
    First of all, by the mean value theorem, $\varphi'(2^k) \geq (\varphi(2^{k+1})-\varphi(2^k))/2^{k}$ so we get:
    \begin{align*}
        \dfrac{|F|}{2}\sum_{k=1}^{\log_2 |F|-1} & \varphi'(2^k) 2^k \dfrac{1}{j_{\Gamma,F}(2^k)}
     \geq \dfrac{|F|}{2}\sum_{k=1}^{\log_2 |F|-1} (\varphi(2^{k+1})-\varphi(2^k)) \dfrac{1}{j_{\Gamma,F}(2^k)} \\
    & = \dfrac{|F|}{2}\left[\sum_{k=1}^{\log_2 |F|-1} \varphi(2^k)\left(\dfrac{1}{j_{\Gamma,F}(2^{k-1})} - \dfrac{1}{j_{\Gamma,F}(2^k)} \right) + \dfrac{\varphi(|F|)}{j_{\Gamma,F}(|F|/2)} - \dfrac{\varphi(2)}{j_{\Gamma,F}(1)}\right],
    \end{align*}
    where we used summation by parts in the last step. The proof is now complete.
\end{proof}

\subsection{Applications of Theorem~\ref{thm:SharpLowerBound}.} 

\textbf{Example 1: groups of polynomial growth}. 

Let $\Gamma$ be a group of polynomial growth, i.e. $|B(1,n)| \asymp n^d$ for some $d \in \mathbb{N}$.
By the classical Coulhon--Saloff-Coste inequality~\cite{CS93}, the isoperimetric profile satisfies $j_{\Gamma}(n) \gtrsim n^{1/d}$.
By Proposition~5.5 in Hutchcroft--Tointon~\cite{HT24}, for each $n \in \mathbb{N}$ there exists a connected subset $F_n \subset B(1,n)$ such that $|F_n| \geq |B(1,n)|/10$ and 
$$|\partial A\cap F_n| \gtrsim |A|^{(d-1)/d}$$
for all $A \subset F_n$ with $|A| < |F_n|/2$. Therefore, we have $j_{\Gamma,F_n}(2^k) \asymp 2^{k/d}$ for all $k = 1,..., \log_2 |F_n|-1$. In this case, we have that $1/j_{\Gamma,F_n}(b^k)-1/j_{\Gamma,F_n}(b^{k+1})\gtrsim 1/j_{\Gamma,F_n}(b^k)$ for a sufficiently high base $b>1$. For notational simplicity, we use $2$ here as the base, so $1/j_{\Gamma,F_n}(2^k)-1/j_{\Gamma,F_n}(2^{k+1})\gtrsim 1/j_{\Gamma,F_n}(2^k)$. Therefore, we obtain for every spanning line $L$ of $F_n$ the lower bound
$$\dfrac{1}{|F_n|}\sum_{u,v\in F_n, [u,v]\in E} \varphi(d_L(u,v))\gtrsim \sum_{k=1}^{\log_2 |F_n|-1} \dfrac{\varphi(2^k)}{j_{\Gamma,F_n}(2^k)} \gtrsim \sum_{k=1}^{\log_2 |F_n| - 1} \dfrac{\varphi(2^k)}{2^{k/d}} \ge \sum_{k=1}^{\log_2 |F_n|/d-1} \dfrac{\varphi(2^{kd})}{2^{k}}.$$
In particular, given a spanning line $L$ of $\Gamma$, we can restrict it to $F_n$ (meaning, the unique path between vertices $u,v\in F_n$ is collapsed to a single edge if necessary) and apply this bound. Since under this operation distances do not increase, we obtain Corollary~\ref{cor:LBPolynomial} as well as Theorem~\ref{thm:OptimalLinesZd}. We also observe that after reparameterization, 
$$ \sum_{k=1}^{\log_2 |F_n|/d} \dfrac{\varphi(2^{kd})}{2^{k}}\asymp \sum_{k=1}^{\log_2 |F_n|/d} \dfrac{\varphi(\text{F{\o}l}_\Gamma(2^k))}{2^{k}},$$
which almost matches the upper bound we prove in the next section.

\textbf{Example 2: the lamplighter group.}

It follows from the Coulhon--Saloff-Coste inequality that $\mathbb Z_2 \wr \mathbb Z$ has isoperimetric profile
$j_\Gamma(n) \gtrsim \log n$.
(By the standard F{\o}lner sets we have $j_\Gamma(n) \lesssim \log n$.)
By the internal isoperimetric profile estimate in Appendix~\ref{appendix:internal_isoperimetry_lamplighter},
for every $n\in \mathbb N$ there exists a finite connected subset $F_n \subset \mathbb Z_2 \wr \mathbb Z$ such that
$$\dfrac{|\partial A \cap F_n|}{|A|} \gtrsim \dfrac{1}{j_\Gamma(|A|)} \gtrsim \frac{1}{\log(n)}\;\;\;for\;all\;\emptyset \neq A \subset F_n\;with\;|A| \leq n.$$
Hence, for every $\varphi$ which is increasing, twice differentiable with $\varphi'(t)\sqrt{t}$ non-increasing, we have that
$$
\dfrac{1}{|F_n|}\sum_{u,v\in F_n, [u,v]\in E} \varphi(d_L(u,v)) \gtrsim \sum_{k=1}^{\log_2(n)-1} (\varphi(2^{k+1})-\varphi(2^k)) \dfrac{1}{k}.
$$
In particular, we cannot get a $(\varphi,L_0)$-quantitative orbit equivalence between $\mathbb Z$ and $\mathbb Z_2 \wr \mathbb Z$ for $\varphi(x)=\log x /(1+\log \log x)$, which proves Corollary~\ref{cor:LBLamplighter}. In fact, we can also not get a $(\varphi,L_0)$-quantitative orbit equivalence between $\mathbb Z$ and $\mathbb Z_2 \wr \mathbb Z$ for $\varphi(x)=\log(x)/(1+\log\log(x)\log\log\log(x))$ as well as other examples of this kind.\footnote{More generally, assuming that $\varphi$ additionally satisfies $\varphi'(2^k)\gtrsim \varphi(2^k)/(k2^k)$ for all $k \in \mathbb N$, combined with~\cite[Prop.~6.9 \& 6.19]{DKLT22}, we obtain that  $\sum_{k=1}^{\infty} \varphi(2^k)/k^2<\infty$ is necessary and sufficient for the existence of a $(\varphi,L_0)$-quantitative orbit equivalence. We remark that if the growth of the internal isoperimetric profile does not oscillate too rapidly, in the sense that $1/j_F(2^k) - 1/j_F(2^{k+1}) \gtrsim 1/k^2$ for a suitable finite $F$ with $|F| \to \infty$, then the regularity condition $\varphi'(2^k)\gtrsim \varphi(2^k)/(k2^k)$ can be dropped.}

\section{Construction of spanning lines using percolation} \label{sec:Construction}

This section is devoted to the proof of Theorem~\ref{thm:GeneralConstruction}. We also deduce Corollary~\ref{cor:PolyGrowthUB}.

\begin{theorem}[Construction of spanning lines]
There exists a FIID random spanning line $L$ of $\Gamma$ with the following property. For every unbounded increasing function $\varphi : \mathbb N\to[0,\infty)$,
$$
\max_{e=[u,v]\in E} \mathbb E [\varphi(d_L(u,v))] \lesssim_\varphi \sum_{k=1}^\infty \bigg( e^{-k} \varphi(\text{F{\o}l}_\Gamma(e^k)) + \sum_{t=k}^\infty  \varphi(\text{F{\o}l}_\Gamma(e^t)) e^{-t} \bigg).
$$
\end{theorem}

\begin{proof} {\bf Step 1. Setting up the construction from group-invariant percolation theory.} 

We recall the following construction from the proof of~\cite[Theorem~5.1]{BLPS99}. For the convenience of the reader, we include proofs of its main properties.

Let $A\subset V$ be a finite set. Define a FIID site percolation $\omega$ on $G$ as follows. For each $g\in \Gamma$, remove the set $\partial (gA)$ independently at random with probability $1/|A|$, that is, let $\{Z_g: g\in\Gamma\}$ be i.i.d.~${\rm Ber}(1/|A|)$ random variables and set 
$$
\omega:= V \setminus \bigcup_{g\in \Gamma, Z_g=1}\partial (gA).
$$

\begin{claim} \label{cl:FiniteSetPerc}\begin{itemize}
\item[{\rm (i)}] $\mathbb P(o\notin \omega) \le | \partial A|/ |A|$,
\item[{\rm (ii)}] $\mathbb P(|C(o,\omega)|\le|A|)\ge 1-1/e$.
\end{itemize}
\end{claim}
\begin{proof} (i). Note that $o\notin\omega$ if and only if there exists $g\in \Gamma$ such that $o\in \partial(gA)$ and $Z_g=1$. Since $o\in \partial (gA)=g (\partial A)$ if and only if $g^{-1} \in \partial A$ and $g\mapsto g^{-1}$ is a bijection of $\Gamma$, we have
$$
\mathbb P( o\notin \omega) \le \mathbb E \bigg[ \sum_{g\in\Gamma, g^{-1}\in \partial A}\mathbf 1 \{Z_g =1 \} \bigg] \le |\partial A|/|A|.
$$

(ii). By a similar computation
\begin{align*}
\mathbb P(|C(o,\omega)|\le|A|) & \ge \mathbb P( \exists g\in \Gamma: o\in gA, Z_g =1) = 1 - \prod_{g\in\Gamma, o\in gA} \mathbb P(Z_g=0) \\
& = 1 - \prod_{g\in\Gamma, g^{-1}\in A} (1-1/|A|) = 1- (1-1/|A|)^{|A|} \ge 1-1/e.
\end{align*}
\end{proof}

The above proof also shows that 
$$
\mathbb P ( o \text{ is } A\text{-bounded in } \omega ) \ge 1-1/e,
$$
where we say that $o$ is $A$-bounded in $\omega$ if there exists $g\in\Gamma$ with $o\in gA$ and $Z_g=1$. Note that on this event, $\partial (gA) \subset V\setminus \omega$, meaning that $o$ is contained in a translate of $A$ whose boundary is cut. 

For $n\ge1$, choose $A_n\subset V$ minimal with the property that $|\partial A_n|/|A_n| \le e^{-n}$. It follows that $|A_n|= \text{F{\o}l}_\Gamma(e^n).$ Let $\omega_n$ be the site percolation associated to the set $A_n$ constructed above and let $\omega_1,\omega_2,\ldots$ be independent. For $k\ge1$, define $\xi_k := \bigcap_{n=k}^\infty \omega_n$.
Then $\xi_k$ is a FIID percolation such that $\xi_k\subset \xi_{k'}$ for every $k\le k'$.

\begin{claim}\label{cl:Propxik} \begin{itemize}
\item[{\rm (i)}] $\mathbb P(o\in\xi_k) \ge 1- (e/(e-1))e^{-k}$,
\item[{\rm (ii)}] $\mathbb P(|C(o,\xi_k)|<\infty)=1$.
\end{itemize}
\end{claim}
\begin{proof} (i). By independence, Claim~\ref{cl:FiniteSetPerc}~(i) and Bernoulli's inequality, we have
\begin{align*}
\mathbb P(o\in\xi_k) & = \prod_{n=k}^\infty \mathbb P(o\in \omega_n) \ge \prod_{n=k}^\infty (1-|\partial A_n|/|A_n|) \ge 1- \sum_{n=k}^\infty \frac{|\partial A_n|}{|A_n|} \ge 1- \frac{e}{e-1}e^{-k}.
\end{align*}

(ii). By independence and Claim~\ref{cl:FiniteSetPerc}~(ii), for every $N\ge k$,
\begin{align*}
\mathbb P(|C(o,\xi_k)|<\infty) & \ge \mathbb P(\exists k \le n\le N: |C(o,\omega_n)|\le |A_n|) \\
& = 1- \prod_{n=k}^N (1- \mathbb P( |C(o,\omega_n)| \le |A_n|)) \ge 1-e^{-(N-k)}.
\end{align*}
\end{proof}

Note that the proof of Claim~\ref{cl:Propxik}~(ii) also shows that for every $k\ge1$, 
$$
\mathbb P( \exists n\ge k : o \text{ is } A_n\text{-bounded in } \xi_k ) = 1
$$
with the obvious definition of being $A_n$ bounded in $\xi_k$. For $v\in V$, define $T(v,\xi_k)$ to be the minimal $t\ge k$ such that $v$ is $A_t$-bounded in $\xi_k$. 

\begin{claim} \label{cl:BoundT} For every $k\ge1, t\ge k$: $\mathbb P( T(o,\xi_k) \ge t) \le e^{-(t-k)}$.
\end{claim}
\begin{proof} This follows from the observation below Claim~\ref{cl:FiniteSetPerc} and independence. More precisely, $\mathbb P( T(o,\xi_k) \ge t) = \mathbb P( \forall n=k,\ldots, t-1 : o \text{ is not } A_n\text{-bounded in } \xi_k ) \le (1/e)^{t-k}.$ 
\end{proof}

We now construct a spanning line as in the proof of~\cite[Theorem~5.3]{BLPS99}. For each cluster of $\xi_1$, let $L_1$ be a uniformly chosen line connecting its elements. Note that this is well-defined because all clusters of $\xi_1$ are finite. Next, for each cluster of $\xi_2$ let $L_2$ be a uniformly chosen line which restricts to the previous lines constructed on each $\xi_1$-cluster contained in this $\xi_2$ cluster. Continue inductively and let $L=\bigcup_{k=1}^\infty L_k$ be the limit.

We claim that $L$ is a FIID random spanning line. Indeed, since $\xi_1,\xi_2,\ldots$ are FIID with all clusters finite, $L_1, L_2,\ldots$ are FIID processes. By construction, $L_k\subset L_{k'}\subset L$ and all connected components of $L_k$ are lines for every $1\le k\le k'$. Since for every finite subset $K\subset V$, there exists $k\ge1$ such that $K\subset \xi_k$ by Claim~\ref{cl:Propxik}(i), it also follows that $L$ is a spanning line. 

{\noindent\bf Step 2: Bounding the distortion.} 

It remains to bound the expected distortion of the line $L$ constructed above.  By a slight abuse of notation, we write
$$
d_{L_k}(u,v) := \begin{cases} d_{L_k}(u,v) & \text{if } u,v \in \xi_k, \\ 0 & \text{otherwise.} \end{cases}
$$
Note that $d_{L_k}(u,v) \uparrow d_L(u,v)$ as $k\to\infty$. We now bound the distortion of the lines $L_k$. The case $k=1$ can be handled as follows. For simplicity, we assume that $\varphi(1)=1$ (otherwise we get an additional multiplicative constant depending only on $\varphi$).

\begin{claim} \label{cl:DistortionL1}
Let $e=[u,v]\in E$. Then $\mathbb E[\varphi(d_{L_1}(u,v))] \le e^2 \sum_{t=1}^\infty \varphi(\mbox{F{\o}l}_\Gamma(e^t)) e^{-t}.$
\end{claim}
\begin{proof} Recall that $T(v,\xi_1)$ denotes the minimal $t\ge 1$ such that $v$ is $A_t$-bounded in~$\xi_1$. By Claim~\ref{cl:BoundT}, we have $\mathbb P(T(u,\xi_1)\ge t) \le e^{-(t-1)}$ for all $t\ge 0$ (this holds trivially for $t=0$). Also note that $d_{L_1}(u,v) \le |A_{T(u,\xi_1)}| = \text{F{\o}l}_\Gamma\big(e^{T(u,\xi_1)}\big).$ Hence
\begin{align*}
\mathbb E[\varphi(d_{L_1}(u,v))] & = \sum_{l=1}^\infty \mathbb P(\varphi(d_{L_1}(u,v))\ge l) \le \sum_{t=1}^\infty \varphi(\text{F{\o}l}_\Gamma(e^t)) \mathbb P(\varphi(d_{L_1}(u,v)) \ge \varphi(\text{F{\o}l}_\Gamma(e^{t-1}))) \\
& \le \sum_{t=1}^\infty \varphi(\text{F{\o}l}_\Gamma(e^t)) \mathbb P(d_{L_1}(u,v) \ge \text{F{\o}l}_\Gamma(e^{t-1})) \\
& \le \sum_{t=1}^\infty \varphi(\text{F{\o}l}_\Gamma(e^t)) \mathbb P( T(u,\xi_1)\ge t-1) \\
& \le  e^2 \sum_{t=1}^\infty  \varphi(\text{F{\o}l}_\Gamma(e^t)) e^{-t}.
\end{align*}
\end{proof}

For $k\ge 2$, the following will be more useful. Recall that $T(v,\xi_k)$ denotes the minimal $t\ge k$ such that $v$ is $A_t$-bounded in~$\xi_k$. 

\begin{claim} \label{cl:Distortionk}
Let $k\ge1$. Then $\mathbb E[\varphi(|A_{T(o,\xi_k)}|)] \le \varphi(\text{F{\o}l}_\Gamma(e^k)) + e^{k+1} \sum_{t=k}^\infty  \varphi(\text{F{\o}l}_\Gamma(e^t)) e^{-t}.$
\end{claim}

\begin{proof}
By Claim~\ref{cl:BoundT}, $\mathbb P(T(o,\xi_k)\ge t) \le e^{-(t-k)}$ for all $t\ge k$. Since $|A_{T(o,\xi_k)}| = \text{F{\o}l}_\Gamma\big(e^{T(o,\xi_k)}\big)$, we have
\begin{align*}
\mathbb E[\varphi(|A_{T(o,\xi_k)}|)] & = \sum_{l=1}^\infty \mathbb P(\varphi(|A_{T(o,\xi_k)}|)\ge l) \\
& \le \sum_{l=1}^{\varphi(\text{F{\o}l}_\Gamma(e^k))} \mathbb P( \varphi(|A_{T(o,\xi_k)}|) \ge l ) + \sum_{t=k+1}^\infty \varphi(\text{F{\o}l}_\Gamma(e^t)) \mathbb P(\varphi(|A_{T(o,\xi_k)}|) \ge \varphi(\text{F{\o}l}_\Gamma(e^{t-1}))) \\
& \le \varphi(\text{F{\o}l}_\Gamma(e^k)) + e^{k+1} \sum_{t=k}^\infty  \varphi(\text{F{\o}l}_\Gamma(e^t)) e^{-t},
\end{align*}
by a similar computation as in the proof of the previous claim.
\end{proof}

For $e=[u,v]\in E$, let $S(e)$ denote the minimal $k\ge1$ such that $u,v\in \xi_k$. Then $d_L(u,v)=d_{L_k}(u,v)$ for all $k\ge S(e)$. We note that
$$
\{S(e)=k\}= \{u \notin \omega_{k-1} \text{ or }v \notin \omega_{k-1}\} \cap \{ \forall n\ge k : u,v\in \omega_n\}
$$
and on this event $d_{L_k}(u,v) \le |A_{T(u,\xi_k)}|.$ It follows that
\begin{align*}
\mathbb E[\varphi(d_{L}(u,v))] & = \sum_{k=1}^\infty \mathbb E\big[ \mathbf 1\{S(e)=k\} \varphi(d_{L_k}(u,v))] \le \sum_{k=1}^\infty \mathbb E\big[ \mathbf 1\{S(e)=k\} \varphi(|A_{T(u,\xi_k)}|)] \\
& = \sum_{k=1}^\infty \mathbb E\big[ \mathbf 1\{u \notin \omega_{k-1} \text{ or } v\notin \omega_{k-1} \} \mathbf 1\{\forall n\ge k : u,v\in \omega_n \} \varphi(|A_{T(u,\xi_k)}|)] \\
& = \sum_{k=1}^\infty \mathbb P(u \notin \omega_{k-1} \text{ or } v\notin \omega_{k-1}) \mathbb E\big[ \mathbf 1\{\forall n\ge k : u,v\in \omega_n \} \varphi(|A_{T(u,\xi_k)}|)],
\end{align*}
where we have used the independence of $\omega_{k-1}$ and $\{\omega_n : n\ge k\}$. By Claim~\ref{cl:FiniteSetPerc}~(i), 
$$
\mathbb P(u \notin \omega_{k-1} \text{ or } v\notin \omega_{k-1})  \le 2 \mathbb P(o \notin \omega_{k-1}) \le 2 (|\partial A_{k-1}|/|A_{k-1}|) \le 2 e^{-(k-1)}.
$$
Combining this bound and the upper bound from Claim~\ref{cl:Distortionk}, we arrive at 
\begin{align*}
\mathbb E[\varphi(d_{L}(u,v))] & \le \sum_{k=1}^\infty \mathbb P(u \notin \omega_{k-1} \text{ or } v\notin \omega_{k-1}) \mathbb E\big[ \mathbf 1\{\forall n\ge k : u,v\in \omega_n \} \varphi(|A_{T(u,\xi_k)}|)] \\
& \le 2e \sum_{k=1}^\infty e^{-k} \mathbb E\big[ \varphi(|A_{T(u,\xi_k)}|)]  \\
& \le 2e^2 \sum_{k=1}^\infty \bigg( e^{-k} \varphi(\text{F{\o}l}_\Gamma(e^k)) + \sum_{t=k}^\infty  \varphi(\text{F{\o}l}_\Gamma(e^t)) e^{-t} \bigg),
\end{align*}
which completes the proof. \end{proof}

\begin{proof}[Proof of Corollary~\ref{cor:PolyGrowthUB}]
    Suppose that $\Gamma$ has polynomial growth of degree $d\in\mathbb N$. Classical isoperimetry tells us that $\text{F{\o}l}_\Gamma(n) \asymp n^{d}$. Consider $\varphi(x)=x^{1/d}/(1+\log^\beta(x))$, $\beta>2$. By Theorem~\ref{thm:GeneralConstruction}, there exists a FIID random spanning line $L$ of $\Gamma$ such that 
    $$
    \sup_{e=[u,v]\in E} \mathbb E [\varphi(d_L(u,v))] \lesssim \sum_{k=1}^\infty \bigg( k^{-\beta} + \sum_{t=k}^\infty t^{-\beta} \bigg) \lesssim \sum_{k=1}^\infty \big(k^{-\beta} + k^{1-\beta} \big) <\infty
    $$
    since $\beta>2$.
\end{proof}

We may point out again that Corollary~\ref{cor:PolyGrowthUB} does not match the optimal bound for~$\mathbb Z^d$ (by~\eqref{equ:ExistenceZd} and Theorem~\ref{thm:OptimalLinesZd}). This gap is due to the fact that the above proofs use two scales, one of which is unnecessary for $\mathbb Z^d$ because we have access to well-behaved tilings. We finish this section with a generalized version of this observation.

\begin{cor} \label{cor:PercolationConstructionTiling}
Let $\xi_1,\xi_2,\ldots$ be an increasing sequence of FIID site percolations. Suppose that $1=:\varepsilon_0,\varepsilon_1,\varepsilon_2,\ldots$ is a sequence of positive reals such that $\varepsilon_k\to0$ and $N_1,N_2,\ldots$ is a sequence of integers such that $\mathbb P(o \notin \xi_k) \le \varepsilon_k$ and all clusters of $\xi_k$ are of size at most $N_k$ almost surely. Then there exists a FIID random spanning line $L$ of $\Gamma$ such that for every unbounded increasing function $\varphi : \mathbb N\to[0,\infty)$,
$$
\sup_{e=[u,v]\in E} \mathbb E [\varphi(d_L(u,v))] \lesssim_\varphi \sum_{k=1}^\infty \varphi(N_k) \varepsilon_{k-1}.
$$
\end{cor}

In the case of $\mathbb Z^d$, invariant tilings by dyadic boxes can be used to construct percolations satisfying the assumptions of Corollary~\ref{cor:PercolationConstructionTiling} with $\varepsilon_k=O(2^{-k})$ and $N_k=O(2^{kd})$, and thus in particular recover the optimal results for lines. 

Corollary~\ref{cor:PercolationConstructionTiling} is closely related to \cite[Proposition 6.9]{DKLT22} and it is possible to build more examples assuming the existence of a controlled F{\o}lner tiling sequence as introduced in~\cite{DKLT22}.

\section{Tree exponents of lamplighter groups} \label{sec:TreeExp}

In this section, we prove our results about tree exponents.

\begin{lemma}[$L^1$-compression obstruction] 
For any finitely generated group $\Gamma$, ${\rm TreeExp}(\Gamma)\le\alpha_1^{\scriptscriptstyle{*}}(\Gamma)$. 
\end{lemma}
\begin{proof}
    Let $0< \alpha < 1$.
    Fix any random spanning tree $T$ of $\Gamma$.
    Assume that $D:=\sup_{u \sim v} \mathbb{E} d_T(u,v)^\alpha < \infty$.
    Assume also that the tree has bounded jumps: there exists $C>0$ such that for almost every spanning tree $T$ and every edge $u \sim_T v$ of the tree, we have $d_G(u,v) \leq C$.
    
    For any pair of points $g,h \in \Gamma$,
    we claim that $d_T(g,h) \geq d_G(g,h)/C$ almost surely.
    To see this, take the shortest path along the tree from $g$ to $h$. 
    Denote this path by $g=g_0 \sim_T g_1 \sim_T g_2 \sim_T \ldots \sim_T g_n := h$ where $n = d_T(g,h)$.
    For every $i \in [n]$ we have $d_G(g_i,g_{i-1}) \leq C = C d_T(g_i,g_{i-1})$ and summing over $i$:
    \[d_G(g,h) \leq \sum_{i=1}^n d_G(g_i,g_{i-1}) \leq C \sum_{i=1}^n d_T(g_i,g_{i-1}) = C d_T(g,h).\]
    
    Next, since $d_T^\alpha$ is still a metric (by concavity), we can apply the triangle inequality on the path from $g$ to $h$ on the Cayley graph $G$ and obtain:
    
    $$\dfrac{1}{C^\alpha} d_G(g,h)^\alpha \leq \mathbb{E} d_T(g,h)^\alpha \leq d_G(g,h) \sup_{u \sim v} \mathbb{E} d_T(u,v)^\alpha = D d_G(g,h).$$

    Finally, we claim that the metric $(g,h) \mapsto \mathbb{E} d_T(g,h)^\alpha$ embeds into $L_1$ with constant bi-Lipschitz distortion. 
    We deduce that 
    $\alpha\le \alpha_1^{*}(\Gamma)$, and the proof follows.
    
    To show the claim, recall first that every tree $T$ has Nagata dimension $1$ with constant $2$ (that is, for every $r>0$ there exists a partition of the tree into sets of diameter $2r$ such that any ball of radius $r$ around any point intersects at most two sets in the partition).
    By \cite[Lemma~5.1 \& Theorem~5.2]{NS11},
    the metric $(g,h) \mapsto d_T(g,h)^\alpha$ embeds into $L_2$ with bi-Lipschitz distortion $O_\alpha(1)$.
    It is a classical fact that $L_2$ embeds isometrically into $L_1$, hence the metric $(g,h) \mapsto d_T(g,h)^\alpha$ embeds into $L_1$ with distortion $O_\alpha(1)$ for every sample tree $T$.
    Denote this embedding by $\varphi_T: \Gamma \to L_1$.
    As a consequence, the map $g \mapsto (\varphi_T(g))_T$ is a bi-Lipschitz embedding of the metric $(g,h) \mapsto \mathbb Ed_T(g,h)^\alpha$ into an $L_1$-metric (namely, the $L_1$ direct sum of $L_1$ metrics), and the claim follows.
\end{proof}

We split the proof of Theorem \ref{thm:LampTrees} into upper and lower bounds.

\begin{theorem}[Construction of spanning trees] For every $d\ge1$, we have that ${\rm TreeExp}(\mathbb Z_2\wr \mathbb Z^d)\ge\frac{1}{d}$.
\end{theorem}
\begin{proof} We work in the standard Cayley graphs with edges associated to moving the pointer one step or edit the lamp at the position of the pointer. For simplicity, we start with the case $d=1$.

\noindent{\bf Case 1. Construction for the $1$-dimensional lamplighter.} 

For $n\ge1$, consider the F{\o}lner sets
$$
K_{n} =  \big\{(\varphi, y)\in \mathbb Z_2 \wr \mathbb Z : {\rm supp} (\varphi)\subset[-2^n,2^n), y\in [-2^n,2^n) \big\}.
$$
Note that $|\partial_E K_{n}|/|K_{n}| \lesssim 2^{-n}$ and ${\rm diam} K_{n} \lesssim 2^{n}$. We will now construct a ``hierarchical" spanning tree of $K_{n}$ with matching diameter at every scale. 

\noindent{\bf Step 1.1. Constructing a hierarchical spanning tree.}

Note that $K_{n}$ can be decomposed into $2^{2^{n}+1}$ sub-graphs, which we will call clusters, each isomorphic to $K_{n-1}$, as follows. 
\begin{itemize}
    \item Positive clusters: fix $\varphi:[-2^n,0)\to\mathbb Z_2$ and set
    $$
    C_\varphi^+  := \{ (\psi,y) : y\in[0,2^n), \psi_{|[-2^n,0)} \equiv \varphi \}.
    $$
    \item Negative clusters: fix $\varphi:[0,2^n)\to\mathbb Z_2$ and set
    $$
    C_\varphi^-  := \{ (\psi,y) : y\in[-2^n,0), \psi_{|[0,2^n)} \equiv \varphi \}.
    $$
\end{itemize}
Note that any two positive, resp.~negative, clusters do not share an edge in the Cayley graph while every pair of clusters, such that one is positive and one is negative, shares a unique edge (corresponding to moving the pointer from $0$ to $-1$). 

We define our spanning tree recursively. The spanning tree $T_0$ of $K_0$ is the one obtained by removing the pointer edge connecting $(\delta_{-1} + \delta_{0}, -1)$ to $(\delta_{-1} + \delta_{0}, 0)$.
Given the spanning tree $T_{n-1}$ for $K_{n-1}$, move this spanning tree to each cluster of $K_n$ by the canonical isomorphism (given by left-multiplication by $(\varphi,2^{n-1})$ for positive, and left-multiplication by $(\varphi,-2^{n-1})$ for negative clusters). For each negative cluster, add the unique edge connecting it to $C_{\bf 0}^+$, where $\bf 0$ is the constant zero function. For each positive cluster, add the unique edge connecting it to $C_{\bf 0}^-$. Denote the resulting graph by $T_n$.

It follows inductively that each $T_n$ is connected and has no cycles, hence is a spanning tree of $K_n$.
Observe that by construction, the spanning tree is hierarchical in the sense that the sub-graph of $T_n$ induced on each cluster of $K_n$ is graph isomorphic to $T_{n-1}$.

Alternatively, we can describe the spanning tree $T_n$ of $K_n$ in the following way.
Keep all the edit lamp edges. 
For each scale $k = 1,...,n+1$, consider the standard dyadic intervals of length $2^k$ which partition $[-2^n,2^n)$.
For each $x \in [-2^n,2^n)$ denote by $I_{{\rm split}}$ the unique dyadic interval whose midpoint is $\{x,x+1\}$.
Then $I_{\rm split} = I_{\rm left} \cup I_{\rm right}$ where $x \in I_{\rm left}$, $x+1 \in I_{\rm right}$ and $I_{\rm left}, I_{\rm right}$ are standard dyadic intervals.
The spanning tree keeps the pointer edge $(\varphi,x) \sim (\varphi,x+1)$ if and only if 
$$
\varphi_{|I_{\rm left}} \equiv {\bf0} \quad \mbox{or} \quad \varphi_{|I_{\rm right}} \equiv {\bf 0}.
$$

\noindent{\bf Step 1.2. Estimating the diameter.}

\begin{lemma} \label{lm:LampTreeDiam}
    For each $n \in \mathbb{N}$,
    $${\rm diam}(T_n) \leq 16 \cdot 2^n$$
\end{lemma}
\begin{proof}
    It suffices to prove that for any $(\varphi,x) \in K_n$ we have:
    $$d_{T_n}((\varphi,x), ({\bf 0}, -2^n)) \leq 8 \cdot 2^{n}.$$
    We will do this by carefully defining a path along the tree.
    
    The key subtlety is editing the lamps to match $\varphi$ while also ensuring that the pointer ends up at position $x$.
    For example, consider the following path on the lamplighter graph: move the pointer from $-2^{n}$ to $2^n-1$ in a straight line while editing the lamps to match $\varphi$ and then move the pointer to $x$.
    This path does not lie in the spanning tree; indeed, after editing all the lamps, it is not possible for the pointer to move from $2^n-1$ to $x$ because moving between dyadic intervals requires at least one of the two intervals to have only zero lamps.

    Split $[-2^n,2^n) = I_1 \cup J_1$ into two disjoint intervals of half the length such that $x \in I_1$.
    Now split $I_1 = I_2 \cup J_2$ into two disjoint intervals of half the length such that $x \in I_2$.
    Continuing recursively, we obtain the decomposition:
    $$[-2^n,2^n) = \{x\} \cup \bigcup_{k=1}^{n+1} J_k$$
    where $J_k$ is an interval of length $2^{n+1-k}$.

    We construct the path from $({\bf 0}, -2^n)$ to $(\varphi,x)$ as follows.
    Move the pointer to the endpoint of $J_1$ that is the furthest away from $x$ (without editing any lamps).
    Start traversing the points of $J_1$ via a straight path towards $x$, and edit the lamps of $\varphi$ in the process.
    Continue recursively.
    For each $k = 1,2,...,n-1$, move the pointer to the endpoint of $J_k$ that is the furthest away from $x$ (without editing any lamps).
    Start traversing the points of $J_k$ via a straight path towards $x$, and edit the lamps of $\varphi$ in the process.
    At the end, we arrive at $(\varphi,x)$.

    Observe that every pointer movement moves to a dyadic interval where the lamps are all zero, therefore we have defined a path in the spanning tree. It remains to estimate the length of this path.
    Observe that each lamp is edited at most once, therefore this path uses at most $2^{n+1}$ lamp edges.
    Next, observe that once $J_k$ is visited, the entire path is confined in $I_{k}$.
    In each step in the for-loop, the pointer moves by at most $3 \cdot 2^{n+1-k}$ steps.
    Overall, we have:
    $$d_{T_n}((\varphi,x), ({\bf 0}, -2^n)) \leq 2^{n+1} + \sum_{k=1}^{n+1} 3\cdot 2^{n-k+1} \le 8 \cdot 2^{n},$$
    which finishes the proof of the lemma.
\end{proof}

\noindent{\bf Step 1.3. Applying a random translation and estimating the expected distortion.}

We now construct the random spanning tree on $\mathbb Z_2\wr \mathbb Z$.
Since each positive or negative cluster of $K_n$ is graph isomorphic to $K_{n-1}$, we have a nested sequence of partitions of $\mathbb Z_2\wr \mathbb Z$ for each $n \in \mathbb N$ into subsets which are graph isomorphic to $K_n$.
By the inductive construction of the spanning tree $T_n$, we see that there is a well-defined spanning tree $T_\infty$ on $\mathbb Z_2\wr \mathbb Z$.
To obtain an invariant random spanning tree $T$ of $\mathbb Z_2\wr \mathbb Z$, we apply a random translation of $T_\infty$ by a point in a F{\o}lner set $F_n$ and take a weakly convergent subsequence as $n\to\infty$ (strictly speaking, the limit $T$ could be a forest but the estimate on the expected distance below implies that it is connected).

We next analyze the distortion of this tree.
Let $\varepsilon>0$. We want to show the estimate:
$$\mathbb{E} d_T((\varphi,x), (\psi,y))^{1-\varepsilon} \lesssim_\varepsilon 1\;\;\;\mbox{for all}\;(\varphi,x)\sim(\psi,y).$$

Let $e$ be the edge between $(\varphi,x)$ and $(\psi,y)$. We define $S(e)$ to be the smallest scale $n$ such that $(\varphi,x)$ and $(\psi,y)$ belong to a copy of $T_n$. Observe that 
$$
\mathbb P(S(e)\ge n)\le \mathbb P(e \mbox{ does not belong to one piece of the scale } (n-1)\mbox{-partition}) \le |\partial K_{n-1}|/|K_{n-1}| \lesssim 2^{-n}.
$$
Moreover, by the definition of $S(e)$ and Lemma \ref{lm:LampTreeDiam}, we have
$$
d_T((\varphi,x), (\psi,y)) \le {\rm diam} (T_{S(e)}) \lesssim 2^{S(e)}.
$$
To shorten notation, set $u:=(\varphi,x)$, and $v:=(\psi,y)$. We then have the layer-cake estimate
\begin{align*}
\mathbb E[d_T(u,v)^{1-\varepsilon}] & = \sum_{k=1}^\infty \mathbb P(d_T(u,v)^{1-\varepsilon} \ge k) \\
& \le \sum_{t=0}^\infty 2^{t(1-\varepsilon)}\mathbb P(d_T(u,v)^{1-\varepsilon} \ge 2^{t(1-\varepsilon)}) \\
& = \sum_{t=0}^\infty 2^{t(1-\varepsilon)}\mathbb P(d_T(u,v) \ge 2^t) \\
& \le \sum_{t=0}^\infty 2^{t(1-\varepsilon)}\mathbb P(S(e) \ge t) \lesssim \sum_{t=0}^\infty 2^{-\varepsilon t} \lesssim_\varepsilon 1.
\end{align*}
This finishes the proof in the case $d=1$.

\medskip

\noindent{\bf Case 2. Construction for the $d$-dimensional lamplighter.}

For $n\ge1$, consider the F{\o}lner sets
$$
K_{n,d} =  \big\{(\varphi, y)\in \mathbb Z_2 \wr \mathbb Z^d : {\rm supp} (\varphi)\subset[-2^n,2^n)^d, y\in [-2^n,2^n)^d \big\}.
$$
Note that $|\partial_E K_{n,d}|/|K_{n,d}| \lesssim 2^{-n}$ and ${\rm diam} K_{n,d} \lesssim 2^{nd}$. We will now construct a ``hierarchical" spanning tree of $K_{n,d}$ with matching diameter at every scale. 

Consider the Hilbert space-filling line in $[-2^n,2^n)^d$, compare e.g.~Appendix \ref{appendix:linesZd}.
Denote by $\Phi_n: [0,2^{(n+1)d}) \to [-2^n,2^n)^d$ its natural bijection.
Observe that any standard dyadic interval in $[0,2^{(n+1)d})$ of scale $k$ corresponds to a subset of a box of scale $\lfloor k/d \rfloor+1$ which is the union of $2^{d(k/d-\lfloor k/d \rfloor)}$ many scale $\lfloor k/d \rfloor$ sub-boxes.
Consider the subgraph of $K_{n,d}$ which consists of all edit-lamp edges but only those pointer edges along edges in the spanning line given by $\Phi_n$. Observe that this subgraph is isomorphic to $K_{nd}=\mathbb{Z}_2\wr[0,2^{(n+1)d})$.
The spanning tree $T_{n,d}$ of $K_{n,d}$ is then given by the image under $\Phi_n$ for the spanning tree $T_{(n+1)d-1}$ of $K_{(n+1)d-1}$ from Case 1.
By construction,  $T_{n,d}$ is then a spanning tree and it satisfies the diameter bound ${\rm diam}(T_{n,d}) \lesssim_d 2^{nd}$ by Lemma~\ref{lm:LampTreeDiam}.

We decompose $K_{n,d}$ into subgraphs, which we call clusters, of $2^d$ different types indexed by $\delta \in \{-1,0\}^d$. (These are analogous to the positive and negative clusters from the $d=1$ case). Each cluster is graph-isomorphic to $K_{n-1,d}$.
We denote by $(I_\delta)_{\delta \in \{-1,0\}^d}$ the $2^d$ canonical sub-boxes of $[-2^n,2^n)^d$ of sidelength $2^n$.
More precisely, for each $\delta \in \{-1,0\}^d$, $I_\delta = \prod_{i=1}^d J_{\delta_i}$ is the product of the intervals $J_{\delta_i}$, where $J_{-1} = [-2^n,0)$ and $J_{0} = [0,2^n)$. For each $\delta\in\{-1,0\}^d$ and $\varphi: [-2^{n}, 2^n)^d \setminus I_\delta \to \mathbb Z_2$, consider the following cluster:
$$C_\varphi^\delta := \{(\psi, y): y \in I_\delta, \psi_{|[-2^{n}, 2^n)^d \setminus I_\delta}\equiv \varphi\}.$$
Note that these clusters define a partition of $K_{n,d}$ into pieces graph-isomorphic to $K_{n-1,d}$.
Observe that the spanning line $\Phi_n$ maps each dyadic interval of scale $n-d$ to a sub-box $I_{\delta}$ on which $\Phi_n$ is identical to $\Phi_{n-1}$ modulo a rotation.
This implies, in particular, that the spanning tree $T_{n,d}$ on each cluster is graph isomorphic to $T_{n-1,d}$.

The rest of the proof is identical to the $d=1$ case with the only exception that we replace the exponent $1-\varepsilon$ by $1/d-\varepsilon$ and use the estimate ${\rm diam}(T_{n,d}) \lesssim_d 2^{nd}$ instead of Lemma~\ref{lm:LampTreeDiam}. \end{proof}

\begin{theorem}[Obstruction for spanning trees] For every $d\ge1$, we have that ${\rm TreeExp}(\mathbb Z_2\wr \mathbb Z^d)\le\frac{1}{d}$.
\end{theorem}
\begin{proof}
Recall that the {\bf Hamming cube} $H_n$ is the graph with vertex set $\{0,1\}^n$ and edges between every pair of vertices which differ in exactly one coordinate. 

We use the following lemma which is a special case of an embedding due to~\cite{GRR26}.

\begin{lemma}[Gartland-Randrianantoanina-Randrianarivony~\cite{GRR26}] \label{cl:Hamming2} Let $d\ge2$. The standard Cayley graph of $\mathbb Z_2\wr\mathbb Z^d$ contains $(1,L)$-bi-Lipschitz copies of $(H_n,n^{1/{(d-1)}}d_{H_n})$ for a constant $L>0$.
\end{lemma}
\begin{proof} Without loss of generality $m:= n^{1/(d-1)}$ is an integer. Consider $A:= \{1,2,3,...,m\} \times \vec{0} \in \z^d$, where $\vec{0}$ is the origin in $\z^{d-1}$, and $I:= \{0\} \times [m]^{d-1}$, which will index the coordinates of the Hamming cube. Given each $\epsilon \in \{0,1\}^n = \{0,1\}^{I}$ consider the TSP configuration with the pointer at $\vec{0} \in \z^d$ and the following lamp configurations:
\begin{itemize}
\item All the lamps outside $[m]^d$ are off.
\item For each $x \in I$, the lamps in $A + x$ are on if and only if $\epsilon_x = 1$.
\end{itemize}
It is routine to check that this embedding satisfies the claim.
\end{proof}

The next lemma shows that Hamming cubes cannot be approximated well by tree metrics for any scale. It follows from the proof of~\cite[Theorem~6.7]{AKPW95}.

\begin{lemma}[Alon-Karp-Peleg-West~\cite{AKPW95}] \label{lm:TreeMetricsHamming} Let $\rho$ be a tree metric on $H_n$ such that $\rho\ge s d_{H_n}$ for some $s>0$. Then a uniformly sampled edge $e=[x,y]\in E(H_n)$ satisfies $\mathbb P(\rho(x,y)\ge sn/80)\ge 1/4$.
\end{lemma}

Lemma~\ref{lm:TreeMetricsHamming} readily yields the following obstruction to being approximated well by random trees.

\begin{lemma} \label{lm:HammingObstruction}
Let $G$ be a locally finite, connected graph which contains $(1,L)$-bi-Lipschitz copies of $(H_n, s_n d_{H_n})$ for some $s_n>0$ and a constant $L>0$. Let $T\subset G$ be a random spanning tree. Then there exist $u,v\in G$ with $d_G(u,v)\le L \cdot s_n$ and
$$
\mathbb E[ \varphi(d_T(u,v)) ] \ge \varphi(s_n n/80)/4
$$
for every non-decreasing function $\varphi: \mathbb N \to[0,\infty)$. In particular, if $\varphi: [0,\infty) \to[0,\infty)$ is a concave homeomorphism such that $\sup_{e=[u,v]\in E} \mathbb E[ \varphi(d_T(u,v))]<\infty$, then there exist $u,v\in G$ with
$$
\varphi(s_n n) \lesssim \mathbb E[ \varphi(d_T(u,v)) ] \lesssim s_n.
$$
\end{lemma}
\begin{proof} Let $f_n$ denote the $(1,L)$-bi-Lipschitz embeddings of $(H_n, s_n d_{H_n})$. Note that $d_T$ restricted to $f_n(H_n)$ is a tree metric such that $d_T \ge d_G \ge s_n d_{H_n}$. By Lemma~\ref{lm:TreeMetricsHamming} applied with $\rho=d_T\circ f_n$ and $s=s_n$, a uniformly sampled edge $e=[x,y]\in E(H_n)$ satisfies 
$$
\mathbb P^e(d_T(f_n(x),f_n(y))\ge s_n n/80)\ge 1/4
$$
for every realization of $T$. Using Fubini-Tonelli, 
$$
\mathbb E^{e} \Big[ \mathbb P^T(d_T(f_n(x),f_n(y))\ge s_n n/80) \Big] \ge 1/4.
$$
Hence there exists $e=[x,y]\in E(H_n)$ such that $u:=f_n(x)$ and $v:=f_n(y)$ satisfy $d_G(u,v)\le L s_n$ and, moreover, $\mathbb P( d_T(u,v) \ge s_n n/80) \ge 1/4$ which implies
$$
\mathbb E [\varphi(d_T(u,v))] \ge \frac{1}{4} \varphi(s_n n/80).
$$ 

Now, if $\varphi: [0,\infty) \to[0,\infty)$ is a concave homeomorphism such that $\sup_{e=[u,v]\in E} \mathbb E[ \varphi(d_T(u,v))]<\infty$, then
$$
\mathbb E [\varphi(d_T(u,v))] \ge \frac{1}{4} \varphi(s_n n/80) \gtrsim \varphi(s_n n)
$$ 
and, by sub-additivity, 
$$
\mathbb E [\varphi(d_T(u,v))] \le \sup_{e=[u,v]\in E} \mathbb E[ \varphi(d_T(u,v))] \cdot L \cdot s_n \lesssim s_n.
$$
Combining the last two inequalities proves the lemma.
\end{proof}   

We now finish the proof of the upper bound. For $d=1$, there is nothing to show. For $d\ge2$, suppose that $T$ is a random spanning tree of $\mathbb Z_2\wr\mathbb Z^d$ such that $\sup_{e=[u,v]\in E} \mathbb E[ d_T(u,v)^\alpha]<\infty$ for some~$\alpha\le 1$. By Lemma~\ref{cl:Hamming2} and Lemma~\ref{lm:HammingObstruction} applied with $s_n=n^{1/(d-1)}$ and $\varphi(t)=t^\alpha$, we obtain that
$$
n^{\alpha d/(d-1)}=\varphi(s_n n) \lesssim n^{1/(d-1)}.
$$
Rearranging shows that $\alpha\le 1/d$, as claimed. 
\end{proof}

\appendix

\section{Spanning lines in $\mathbb Z^d$} \label{appendix:linesZd}

The following construction is standard and is included in this paper for the sake of exposition and completeness.

\begin{prop}[Optimal spanning line in the plane] \label{thm:OptLinePlane} There exists an invariant random spanning line $L\subset\mathbb Z^2$ such that for every $\beta>1$
\begin{equation} \label{equ:OptLinePlane}
\max_{e=[u,v]\in E(\mathbb Z^2)} \mathbb E \bigg[ \frac{d_L(u,v)^{1/2}}{1+\log^\beta(d_L(u,v))} \bigg] < \infty.
\end{equation}
In particular, $\max \{ \mathbb E [ d_L(u,v)^{\alpha}] : e=[u,v]\in E(\mathbb Z^2) \}  < \infty$ for every $0<\alpha<1/2$.
\end{prop}

We explicitly construct $L$ as a weak limit of randomized Hilbert space-filling curves on large boxes. This is also the reason we single out the case $d=2$ because it makes the construction particularly clear. 

{\noindent\bf Proof of Proposition~\ref{thm:OptLinePlane}.}  \\
We start by constructing a sequence $L_n$ of random spanning lines, where $L_n$ is a spanning line of the torus $Q_n:=(\mathbb Z/2^n)^2$. 

We first define a linear order on $[2^n]_0^2:=\{0,1,\ldots,2^n-1\}^2$. For $n=1$, order points based on the rule
$$
(0,0)<(0,1)<(1,1)<(1,0).
$$
Continue recursively as follows. Suppose that a linear order on $[2^n]_0^2$ has been constructed. Define a linear order on $[2^{n+1}]_0^2$ by partitioning it into four copies of $[2^n]_0^2$ based at $(0,0),(2^n,0),(0,2^n)$ and $(2^n,2^n)$. On each copy, put a copy of the order on $[2^n]_0^2$ possibly after applying a rotation or reflection in such a way that we obtain a linear order that induces a subgraph.

Equivalently, note that every $x\in [2^n]_0$ has a unique base $2$ expansion as $x=\sum_{k=0}^{n-1} x(k) 2^k$ with $x(k) \in\{0,1\}$. For $(x_1,y_1),(x_2,y_2)\in [2^n]_0^2$, the procedure corresponds to looking at the first digits base $2$, which are
$$
(x_1(n-1),y_1(n-1)) \quad \mbox{and} \quad (x_2(n-1),y_2(n-1)).
$$
When these are not the same, the points $(x_1,y_1)$ and $(x_2,y_2)$ are ordered according to some ordering of $\{0,1\}^2$, otherwise we continue with the next digit. As described above, there exists a choice of these orderings such that we obtain a complete linear order. Identify this ordering with a spanning line $\ell_n$ of the torus $Q_n$ and let $L_n:= \ell_n + Z_n$ where $Z_n$ is chosen uniformly from $Q_n$.

\begin{figure}[h]
 \centering
 \includegraphics[width=6cm, height=6cm]{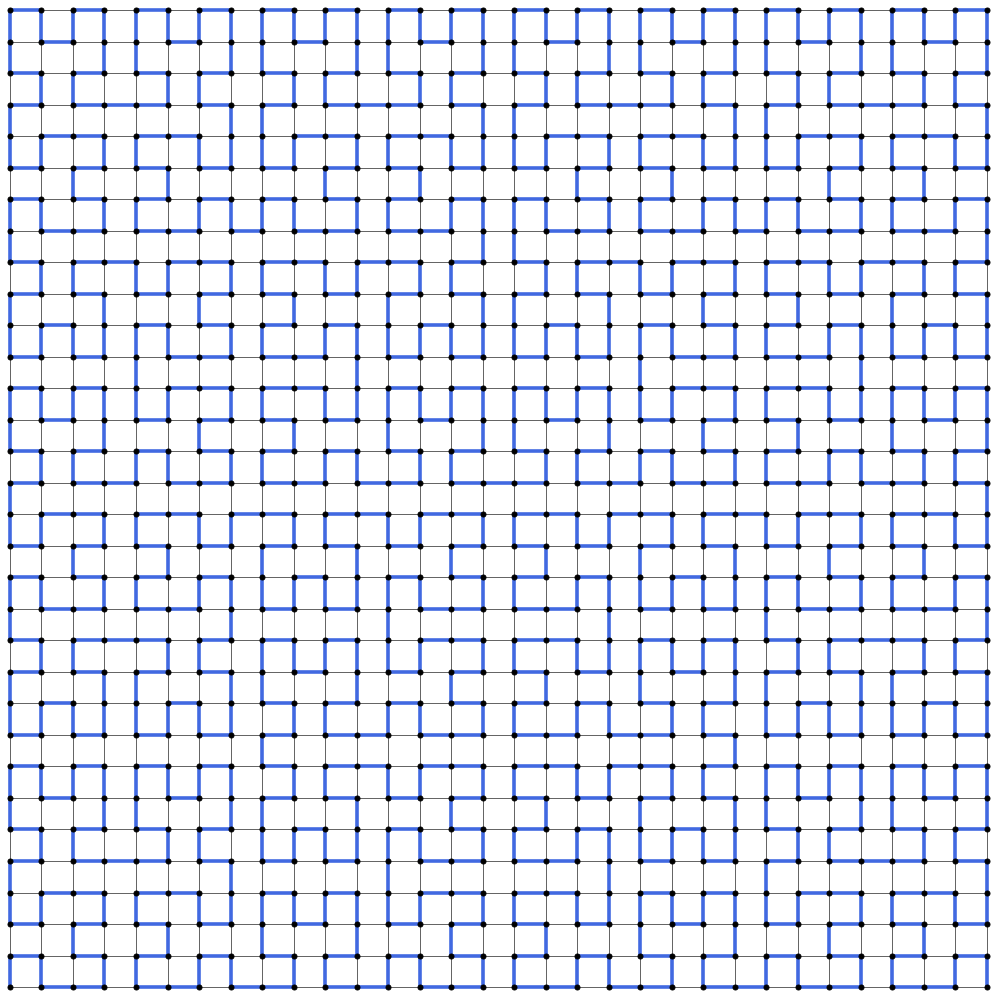} \hspace{10mm}
  \includegraphics[width=6cm, height=6cm]{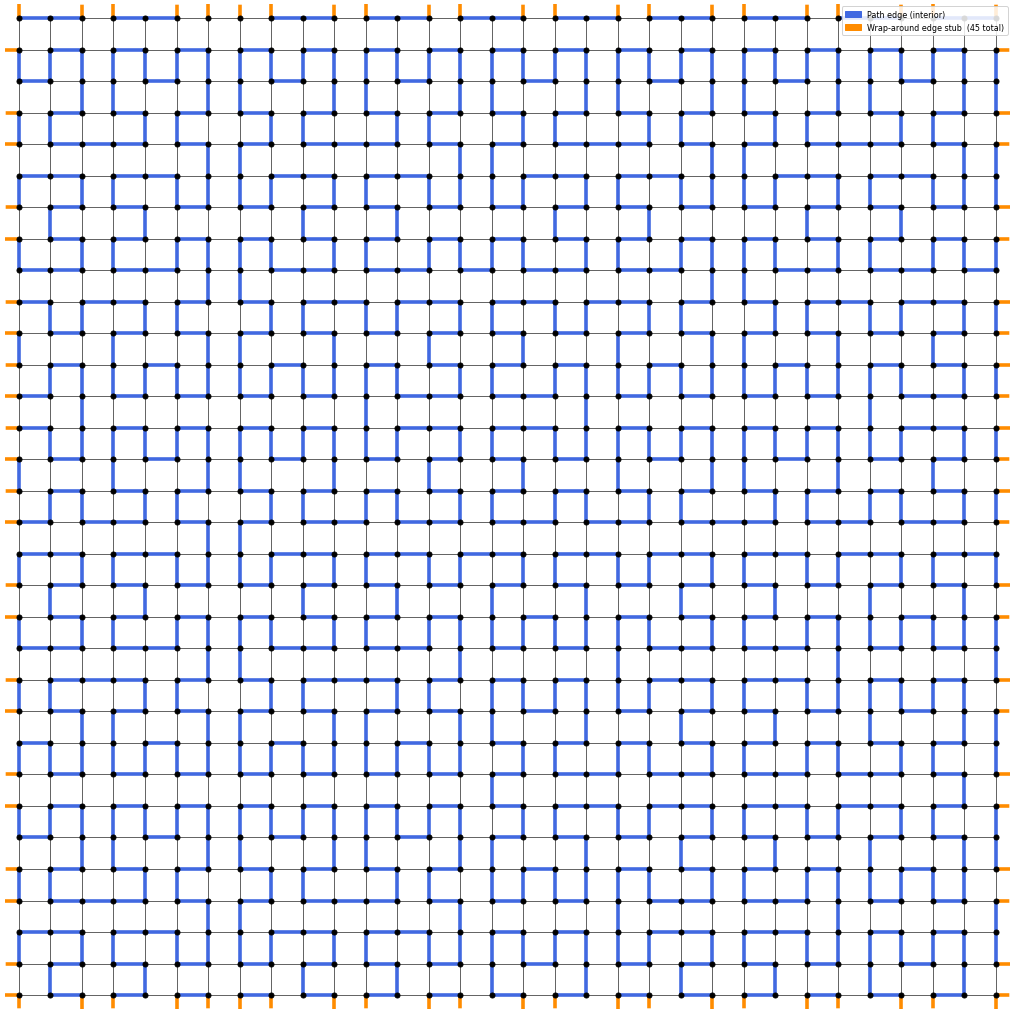}
 \caption{Depiction of the deterministic spanning line $\ell_5$ (left-hand side) and a sample of $L_5$ (right-hand side).}
\end{figure}

\begin{claim} \label{cl:boundsLn} The sequence $L_n$ has the following properties.
\begin{itemize}
\item[{\rm(i)}] For every $\beta>1$,
$$
\max_{e=[u,v]\in E(Q_n)} \mathbb E \bigg[ \frac{d_{L_n}(u,v)^{1/2}}{1+\log^\beta(d_{L_n}(u,v))} \bigg] \lesssim_{\beta} 1. 
$$
\item[{\rm(ii)}] For every $[u,v]\in E$, the sequence $d_{L_n}(u,v)$ is tight.
\end{itemize}
\end{claim}
\begin{proof} (i). Fix $n\ge1$ and set $L:= L_n$ to shorten notation. 

By shift-invariance on the torus, it is sufficient to consider the edges $[\mathbf 0, (1,0)]$ and $[\mathbf 0, (0,1)]$. We will show the uniform bound for $e=[\mathbf 0, (1,0)]$; the argument for the vertical edges is similar.

Let $S(e)$ be the smallest scale $0<t<n$ such that $e \in Q$ for a dyadic box $Q = (l_1 2^t, l_2 2^t) + [2^t]^2$ (where $l_1,l_2 \in [2^{n-t}]$) of sidelength $2^t$ used in the deterministic construction. Because we are applying a random translation $\mathbb P[S(e) \geq t] = 2^{-(t-1)}.$
Moreover $d_L(u,v) \leq 2^{2S(e)}.$

Set $f(s):= s^{1/2}/(1+\log^{\beta}(s))$ and note that $f$ is eventually increasing. By layer-cake decomposition, we obtain
\begin{align}
\mathbb E \bigg[ \frac{d_{L}(u,v)^{1/2}}{1+\log^\beta(d_{L}(u,v))} \bigg] & = \sum_{k=1}^{f(2^{2n})} \mathbb P( f(d_{L}(u,v)) \ge k ) \nonumber \\
& \le \sum_{t=1}^{n} f(2^{2t})\mathbb P( f(d_{L}(u,v)) \ge f(2^{2t})) \nonumber \\
& \lesssim_{\beta}  \sum_{t=1}^{n} f(2^{2t})\mathbb P( d_{L}(u,v) \ge 2^{2t}) \nonumber \\
& \le \sum_{t=1}^{n} f(2^{2t})\mathbb P( S(e) \ge t) \lesssim_{\beta} \sum_{t=1}^{\infty} t^{-\beta} \lesssim_{\beta} 1. \label{equ:upperboundZ2}
\end{align}

(ii). It follows from (i) that for every $0<\alpha<1/2$,
$$
C_\alpha := \sup_{n\ge1} \max_{e=[u,v]\in E(Q_n)} \mathbb E [ d_{L_n}(u,v)^{\alpha} ] < \infty.
$$
Let $t>0$. By Markov's inequality
$$
\mathbb P( d_{L_n}(u,v) \ge t) = \mathbb P( d_{L_n}(u,v)^\alpha \ge t^\alpha) \le \frac{\mathbb E[d_{L_n}(u,v)^\alpha]}{t^\alpha} \le C_\alpha t^{-\alpha}
$$
uniformly in $n\ge1$. Choosing some fixed $0<\alpha<1/2$ above implies tightness.
\end{proof}

\begin{claim} \label{cl:limit}
After passing to a subsequence, we have that $L_n\Rightarrow L$ as $n\to\infty$, where $L$ is a random spanning line of $\mathbb Z^2$ that satisfies \eqref{equ:OptLinePlane}.
\end{claim}
\begin{proof} By compactness, there exist weak limit points. Let $\mu$ be a weak limit point. In particular, $\mu$ is supported on acyclic configurations of degree two. 
It also follows that $\mu$ is invariant and, by~Claim~\ref{cl:boundsLn}(ii), $\mu$ is supported on connected configurations. Thus $\mu$ is the law of an invariant random spanning line $L$ of $\mathbb Z^2$. 

Finally, we show that $L$ satisfies \eqref{equ:OptLinePlane}. Note that  
$$
F(\omega):= \frac{d_{\omega}(u,v)^{1/2}}{1+\log^\beta(d_{\omega}(u,v))} = \sup_{N\ge 1} \frac{d_{\omega}(u,v)^{1/2}}{1+\log^\beta(d_{\omega}(u,v))} \mathbf 1\{ d_\omega(u,v) \le N \}
$$
is lower-semicontinuous on the space of configurations as a supremum of continuous functions. The claim thus follows from weak convergence together with Claim~\ref{cl:boundsLn}(i).
\end{proof}

The above approach extends to optimal invariant spanning lines of $\mathbb Z^d$.
Since the proof is very similar, we omit the details.

\begin{prop}[Optimal spanning lines in $\mathbb Z^d$] \label{thm:OptLineZd} Let $d\ge3$. There exists an invariant random spanning line $L\subset\mathbb Z^d$ such that for every $\beta>1$
\begin{equation} \label{equ:OptLineZd}
\max_{e=[u,v]\in E(\mathbb Z^d)} \mathbb E \bigg[ \frac{d_L(u,v)^{1/d}}{1+\log^\beta(d_L(u,v))} \bigg] < \infty.
\end{equation}
In particular, $\max \{ \mathbb E [ d_L(u,v)^{\alpha}] : e=[u,v]\in E(\mathbb Z^d) \} < \infty$ for every $0<\alpha<1/d$.
\end{prop}

\section{Internal isoperimetric profile for the lamplighter $\mathbb Z_2 \wr \mathbb Z$}\label{appendix:internal_isoperimetry_lamplighter}

The following lemma follows from standard arguments from the literature.

\begin{lemma}[Equivalence between internal isoperimetry and standard isoperimetry.] \label{lm:B1}
    Let $\Gamma$ be a group with isoperimetric profile $j_\Gamma(n)$ and let $j\asymp j_\Gamma$.
    Assume that the $n/\sqrt{j(n)}$ is eventually increasing in $n \in \mathbb N$ and its difference $n/\sqrt{j(n)}-(n-1)/\sqrt{j(n-1)}$ is eventually decreasing in $n \in \mathbb N$.\footnote{These are regularity assumptions and we have not made any additional effort to remove or weaken them because they suffice for our purposes.}  
    Then for every $n \in \mathbb N$ there exists a finite connected subset $F \subset \Gamma$ such that
    $$\dfrac{|\partial A \cap F|}{|A|} \gtrsim \dfrac{1}{j(|A|)}$$
    for all $\emptyset \ne A \subset F$ with $|A| \leq n$.
\end{lemma}
\begin{proof}
    For the purposes of this proof, we denote by $\partial$ the edge boundary instead of the vertex boundary. (Their sizes are equivalent up to constant factors for bounded degree graphs.) We adapt here the argument of Corollary 5.9 in Hutchcroft--Tointon~\cite{HT24}.
    The proof relies on the following simple identity for the edge boundary that goes back to Gournay and Le Coz~\cite{LG23}:
    $$2|\partial A \cap F| = |\partial A| + |\partial A'| - |\partial F|$$
    for all $A \subset F \subset \Gamma$ where $A' = F \setminus A$.

    Fix first an increasing function $\varphi: \mathbb{N} \to [0,\infty)$ with $\lim_{n \to \infty} \phi(n) = \infty$ which has sufficiently slow growth rate.
    For example, $\phi(n) := \sqrt{j(n)}$ will work for this proof.

    By the definition of $j_\Gamma(n)$ and because $j \asymp j_\Gamma$ we have that
    $$ \inf\left\{\dfrac{|\partial F| j(|F|)}{|F|}: F \subset \Gamma \right\} \in(0,\infty).$$
    Consider the sequence of optimization problems:
    $$S(m) := \inf \left\{\dfrac{|\partial F| j(|F|)}{|F| \phi(|F|)}: F \subset \Gamma\; and\;|F| \leq m\right\}.$$
    By the definition of $j(n)$, we have that $S(m) \to 0$ as $m \to \infty$.
    We choose a sequence of sets $\{F_m\}$ which attain the infimum for each $m \in \mathbb N$.
    Because $S(m) > 0$ for every $m$, $S(m)$ is decreasing, and $S(m) \to 0$, we must have that $|F_m| \to \infty$ as $m \to \infty$.

    Fix any $A \subset F_m =:F$.
    By the definition of the above infimum, we have:
    $$\dfrac{|\partial F| j(|F|)}{|F| \phi(|F|)} \leq \dfrac{|\partial A| j(|A|)}{|A| \phi(|A|)}, \;\mbox{ and } \; \dfrac{|\partial F| j(|F|)}{|F| \phi(|F|)} \leq \dfrac{|\partial A'| j(|A'|)}{|A'| \phi(|A'|)}.$$
    We rearrange the inequalities:
    $$|\partial A| \geq |\partial F| \dfrac{|A| j(|F|) \phi(|A|)}{|F|j(|A|) \phi(|F|)}$$
    $$|\partial F| - |\partial A'| \leq \left(1 - \dfrac{|A'| j(|F|) \phi(|A'|)}{|F|j(|A'|) \phi(|F|)}\right) |\partial F|$$
    and we combine them to obtain:
    \[2|\partial A \cap F| = |\partial A| - (|\partial F|- |\partial A'|) \geq |\partial A| - \left(1 - \dfrac{|A'| j(|F|) \phi(|A'|)}{|F|j(|A'|) \phi(|F|)}\right)|\partial F|\]
    \[ \geq |\partial A| \left( 1 - \dfrac{|F| j(|A|) \phi(|F|)}{|A|j(|F|) \phi(|A|)} \left(1 - \dfrac{|A'| j(|F|) \phi(|A'|)}{|F|j(|A'|) \phi(|F|)}\right)\right).\]
    We need to analyze the quantity: 
    $$\left( 1 - \dfrac{|F| j(|A|) \phi(|F|)}{|A|j(|F|) \phi(|A|)} \left(1 - \dfrac{|A'| j(|F|) \phi(|A'|)}{|F|j(|A'|) \phi(|F|)}\right)\right)$$
    and choose $m=|F|$ much larger than $|A| \leq n$ so that this quantity is bounded by $1/2$ from below.
    We plug in $\phi(m) = \sqrt{j(m)}$ and observe that $m \phi(m)/j(m)$ is eventually increasing in $m$.
    The expression now simplifies to:
    \[\left( 1 - \dfrac{m \sqrt{j(n)}}{n\sqrt{j(m)}} \left(1 - \dfrac{(m-n) \sqrt{j(m)} }{m\sqrt{j(m-n)}}\right)\right)\]
    \[
    = 1 - \dfrac{m/\sqrt{j(m)}}{n/\sqrt{j(n)}} + \dfrac{(m-n)/\sqrt{j(m-n)} }{n/\sqrt{j(n)}} \geq^{WANT} 1/2.
    \]
    Rearranging, we wish to show that for every $n \in \mathbb N$ there exists $m \in \mathbb N$ such that:
    \[
    m/\sqrt{j(m)} - (m-n)/\sqrt{j(m-n)} \leq n/(2\sqrt{j(n)}).
    \]
    The proof is complete once we show the following result: for any sublinear eventually increasing function $f: \mathbb N \to (0,\infty)$ with $f(n) \to \infty$ and with decreasing "discrete derivative" $f(n+1)-f(n)$ we have the following property:
    for every $n \in \mathbb N$ there exists $m \in \mathbb N$ such that
    \[f(m) - f(m-n) \leq f(n)/2.\]
    This inequality follows from:
    \[f(m-n+1) - f(m-n) = \max_{m' = m-n,....,m-1} \left(f(m'+1)-f(m')\right) \leq^{WANT} f(n)/(2n).\]
    The RHS does not depend on $m$. Meanwhile the LHS drops to zero as $m \to \infty$:
    $$\lim_{m \to \infty} f(m+1) - f(m) = 0$$
    hence we can choose $m \in \mathbb N$ such that the desired estimate holds and the proof is complete (modulo the technical caveat below).

    It remains to show that the sets $F_m$ are connected.
    For each $n$, replace $F_m$ with its largest connected component; that way the same expansion estimate holds.
    It must be the case that $|F_m| \to \infty$.
    If not, say $|F_m| \leq C$ for each $n$, pick any $n>C$, and put $A:=F_m$ and apply the expansion estimate we just proved to get:
    $0 = |\partial A \cap F_m|/|A| \gtrsim j_{\Gamma}(A)>0$, a contradiction.
\end{proof}


\begin{thebibliography}{WWW98}

\bibitem{AKPW95}
{\sc Alon, N., Karp, R.M., Peleg, D., West, D.} (1995). A graph-theoretic game and its application to the $k$-server problem. {\em SIAM J. Comput.} {\bf 24}(1) 78-100.

\bibitem{AS08}
{\sc Alon, N.} and {\sc Spencer, J.H.} (2008). The Probabilistic Method. John Wiley \& Sons.

\bibitem{A11}
{\sc Austin, T.} (2011). Amenable groups with very poor compression into Lebesgue spaces. {\em Duke Math. J.} {\bf159}(2) 187-222.

\bibitem{A16}
{\sc Austin, T.} (2016). Integrable measure equivalence for groups of polynomial growth. {\em Groups, Geom. Dynam.} {\bf 10} 117-154.

\bibitem{BFS13}
{\sc Bader, U., Furman, A., Sauer, R.} (2013). Integrable measure equivalence and rigidity of hyperbolic lattices. {\em Invent. math.} {\bf 194} 313-379.

\bibitem{Bar96}
\textsc{Bartal, Y.} (1996).
Probabilistic approximation of metric spaces and its algorithmic applications.
In \emph{Proceedings of the 37th Annual Symposium on Foundations of Computer Science},
Burlington, VT, pp.~184--193.

\bibitem{Bar98}
\textsc{Bartal, Y.} (1998).
On approximating arbitrary metrices by tree metrics.
In \emph{Proceedings of the Thirtieth Annual ACM Symposium on the Theory of Computing},
ACM, Dallas, TX, pp.~161--168.

\bibitem{BLPS99} 
{\sc Benjamini, I., Lyons, R., Peres, Y., Schramm, O.} (1999). Group-invariant percolation on graphs. {\em Geom. Funct. Anal.} \textbf{9} 29-66.

\bibitem{BPT17}
{\sc Beringer, D., Pete, G., Timár, A.} (2017). On percolation critical probabilities and unimodular random graphs. {\em Electron. J. Probab.} {\bf 22} 1 - 26.

\bibitem{BK89}
{\sc Burton, R.M.} and {\sc Keane, M.} (1989). Density and uniqueness in percolation. {\em Commun. Math. Phys.} {\bf 121} 501-505.

\bibitem{C25}
{\sc Correia, C.} (2025). On the absence of quantitatively critical measure equivalence couplings. {\em Proc. Amer. Math. Soc.} {\bf 153} 3883-3896.

\bibitem{CS93}
{\sc Coulhon, T.} and {\sc Saloff-Coste, L.} (1993). Isop{é}rim{é}trie pour les groupes et les vari{é}t{é}s. {\em Rev. Mat. Iberoam.} {\bf 9}(2) 293-314.

\bibitem{DKLT22}
{\sc Delabie, T., Koivisto, J., Le Ma{î}tre, F., Tessera, R.} (2022). Quantitative measure equivalence between amenable groups. {\em Ann. Henri Lebesgue} {\bf 5} 1417-1487.

\bibitem{FRT04}
{\sc Fakcharoenphol, J., Rao, S., Talwar, K.} (2004). A tight bound on approximating arbitrary metrics by tree metrics. {\em J. Comput. System Sci.} {\bf 69}(3) 485–497.

\bibitem{G25}
{\sc Gartland, C.} (2025). Hyperbolic metric spaces and stochastic embeddings. {\em Forum Math. Sigma} {\bf 13}:e29 1-44 

\bibitem{GRR26}
{\sc Gartland, C., Randrianantoanina, B., Randrianarivony, N. L.} (2026). Nonlinear type and metric embeddings of lamplighter spaces. {\em arxiv-preprint:} \url{https://arxiv.org/abs/2603.29011}.

\bibitem{GL21}
{\sc Georgakopoulos, A.} and {\sc Lehner, F.} (2021). Invariant spanning double rays in amenable groups. {\em Discrete Math.} {\bf 344}(2) 112207.

\bibitem{LG23}
{\sc Gournay, A.} and {\sc Le Coz, C.} (2023). Separation profile, isoperimetry, growth and compression. {\em Ann. Inst. Fourier} {\bf 73}(4) 1627-1675.

\bibitem{H64}
{\sc Harper, L.H.} (1964). Optimal assignments of numbers to vertices. {\em J.~Soc.~Indust.~Appl.~Math.} {\bf 12}(1) 131-135.

\bibitem{HMT20}
{\sc Hume, D., Mackay, J.M., Tessera, R.} (2020). Poincaré profiles of groups and spaces. {\em Rev. Mat. Iberoam.} {\bf 36}(6) 1835-1886.

\bibitem{HT24}
{\sc Hutchcroft, T.} and {\sc Tointon, M.} (2025). Non-triviality of the phase transition for percolation on finite transitive graphs. {\em J. Eur. Math. Soc.} {\bf 27}(10) 4283–4346.

\bibitem{J26}
{\sc Jiao, C.} (2026). Sharp iterated-logarithmic thresholds for quantitative measure and orbit equivalence between integer lattices. {\em arxiv-preprint:} \url{https://arxiv.org/abs/2609.15816}.

\bibitem{KM04}
{\sc Kechris, A.S.} and {\sc Miller, B.D.} (2004). {\em Topics in Orbit Equivalence}. Lecture notes in mathematics, vol. 1852. Springer, Berlin.

\bibitem{LP16}
{\sc Lyons, R.} and {\sc Peres, Y.} (2016). Probability on Trees and Networks. Cambridge University Press, New York.

\bibitem{MD86}
{\sc Mitchison, G.} and {\sc Durbin, R.} (1986). Optimal numberings of an $N\times N$ array. {\em SIAM J.~Algebraic Discrete Methods} {\bf 7}(4) 571–582.

\bibitem{NP08}
{\sc Naor, A.} and {\sc Peres, Y.} (2008). Embeddings of discrete groups and the speed of random walks. {\em Intern. Math. Res. Notices}, rnn076.

\bibitem{NP11}
{\sc Naor, A.} and {\sc Peres, Y.} (2011). $L_p$ compression, traveling salesmen, and stable walks. {\em Duke Math. J.} {\bf 157}(1) 53-108.

\bibitem{NS11}
{\sc Naor, A.} and {\sc Silberman, L.} (2011). Poincaré inequalities, embeddings, and wild groups. {\em Compositio Math.} {\bf 147} 1546-1572.

\bibitem{OW80}
{\sc Ornstein, D.S.} and {\sc Weiss, B.} (1980). Ergodic Theory of Amenable Group Actions. I. The Rohlin Lemma. {\em Bull. Amer. Math. Soc.} {\bf 2}(1) 161-164

\bibitem{P91}
{\sc Pemantle, R.} (1991). Choosing a Spanning Tree for the Integer Lattice Uniformly. {\em Ann. Probab.} {\bf 19}(4) 1559–1574.

\bibitem{PP00}
{\sc Pemantle, R.} and {\sc Peres, Y.} (2000). Nonamenable products are not treeable. {\em Israel J. Math.} {\bf 118} 147-155.

\bibitem{T19}
{\sc Timár, A.} (2019). One-ended spanning trees in amenable unimodular graphs. {\em Electron. Commun. Probab.} {\bf 24} 1-12. 

\bibitem{vH16}
{\sc van Handel, R.} (2016). Probability in high dimension. {\em Available at:} \url{https://web.math.princeton.edu/~rvan/APC550.pdf}.

\end{thebibliography}
\end{document}